\documentclass[11pt]{amsart}
\usepackage[utf8]{inputenc}
\usepackage[english]{babel}
\usepackage[letterpaper,top=2cm,bottom=2cm,left=3cm,right=3cm,marginparwidth=2.5cm]{geometry}
\usepackage{amsmath,amsfonts,amssymb,amsthm,xcolor,tikz,todonotes,xspace,euscript,nicefrac,mathrsfs,calligra}

\usepackage{csquotes}
\usepackage{xparse}
\usepackage{enumitem}
\usepackage[maxbibnames=99,backend=biber,url=false,style=alphabetic,doi=true,eprint=false]{biblatex}
\renewbibmacro*{url+urldate}{}
\renewbibmacro{in:}{}
\DeclareSourcemap{\maps[datatype=bibtex]{\map{\step[fieldsource=author,match=\regexp{\x{0131}\x{0306}},replace=\regexp{\x{012D}}]}\map{\step[fieldset=file,null]\step[fieldset=abstract,null]\step[fieldset=keywords,null]\step[fieldset=url,null]\step[fieldset=urldate,null]}}}
\AtEveryBibitem{
        \clearfield{isbn}
        \clearlist{location}
        \clearfield{month}
        \clearfield{day}
        \clearfield{series}
        \clearfield{pages}
        \clearlist{language}
        \clearlist{translator}
        \clearfield{urldate}
        \clearfield{pubstate}
        \clearfield{url}
        \clearfield{urlyear}
        \clearfield{urlmonth}
        \clearfield{issn}
}
\usepackage{tikz-cd}
\usepackage[all]{xy}
\usepackage{graphicx}
\usepackage[normalem]{ulem}
\usepackage{bm,stmaryrd}
\usepackage{mathtools}
\usepackage{quiver}

\usepackage{comment}

\usepackage{collectbox}


\makeatletter
\def\@settitle{\begin{center}\baselineskip14\p@\relax
    \bfseries \@title
  \end{center}}
\def\@setauthors{\begingroup
  \def\thanks{\protect\thanks@warning}\trivlist
  \centering\footnotesize \@topsep30\p@\relax
  \advance\@topsep by -\baselineskip
  \item\relax
  \author@andify\authors
  \def\\{\protect\linebreak}{\authors}\ifx\@empty\contribs
  \else
    ,\penalty-3 \space \@setcontribs
    \@closetoccontribs
  \fi
  \endtrivlist
  \endgroup
}
\makeatother
\usepackage[colorlinks=true,allcolors=blue]{hyperref}
\usepackage{zref-clever}
\usepackage{aliascnt}
\zcsetup{cap}
\providecommand{\cref}[1]{\zcref{#1}}
\providecommand{\Cref}[1]{\zcref{#1}}

\zcRefTypeSetup{equation}{
    name-sg=,
    Name-sg=,
    name-pl=,
    Name-pl=
}

\NewDocumentCommand{\NewTheoremWithZref}{ m o m m }{\IfNoValueTF{#2}{\newtheorem{#1}{#3}\zcRefTypeSetup{#1}{name-sg=#3, Name-sg=#3, name-pl=#4, Name-pl=#4}}{\newaliascnt{#1}{#2}\newtheorem{#1}[#1]{#3}\aliascntresetthe{#1}\zcRefTypeSetup{#1}{name-sg=#3, Name-sg=#3, name-pl=#4, Name-pl=#4}}}
\newif\ifBF 
\BFfalse
\newif\ifanindex
\anindextrue
\ifanindex
\usepackage{anindex}
\anindexsetup{
    heading,
    lines,
        title = {Index of Notation},
}
\ExplSyntaxOn
\regex_match:nVF { \c{end} \cB\{ xltabular \cE\} } \g_index_of_notation_tl
  { \tl_gclear:N \g_index_of_notation_tl }
\ExplSyntaxOff

\fi
\newcommand{\Bv}{\mathbf{v}}
\newcommand{\Bw}{\mathbf{w}}
\newtheorem{itheorem}{Theorem}
\zcRefTypeSetup{itheorem}{
    name-sg=theorem,
    Name-sg=Theorem,
    name-pl=theorems,
    Name-pl=Theorems
}

\zcRefTypeSetup{icor}{
    name-sg=corollary,
    Name-sg=Corollary,
    name-pl=corollaries,
    Name-pl=Corollaries
}

\newtheorem{Theorem}{Theorem}[section]
\zcRefTypeSetup{Theorem}{
    name-sg=Theorem,
    Name-sg=Theorem,
    name-pl=Theorems,
    Name-pl=Theorems
}
\NewTheoremWithZref{Proposition}[Theorem]{Proposition}{Propositions}
\NewTheoremWithZref{Lemma}[Theorem]{Lemma}{Lemmas}
\NewTheoremWithZref{Question}[Theorem]{Question}{Questions}
\NewTheoremWithZref{Corollary}[Theorem]{Corollary}{Corollaries}
\NewTheoremWithZref{Conjecture}[Theorem]{Conjecture}{Conjectures}

\NewTheoremWithZref{Definition}[Theorem]{Definition}{Definitions}
\NewTheoremWithZref{Example}[Theorem]{Example}{Examples}
\NewTheoremWithZref{Remark}[Theorem]{Remark}{Remarks}

\numberwithin{equation}{section}

\tikzset{wei/.style={draw=red,double=red!40!white,double distance=1.5pt,thin}}
\newcounter{subeqn}

\makeatletter
\@addtoreset{subeqn}{equation}

\newcommand{\nc}{\newcommand}

\nc{\bla}{{\boldsymbol{\la}}}
\nc{\mmod}{\operatorname{-mod}}
\nc{\h}{\mathfrak h}
\nc{\K}{\Bbbk}
\newcommand{\LtT}{\mathfrak{\tilde t}}

\nc{\LtTl}{\LtT^{(\lambda)}}
\nc{\KK}{\mathbb{K}}
\nc{\LL}{\mathbb{L}}
\nc{\Nl}{\bfN^{\lambda}}
\nc{\Gl}{G_{\lambda}}

\nc{\tGl}{\tG_{\lambda}}
\nc{\Ne}{\bfN^{\eta}}
\nc{\Ge}{G_{\eta}}
\nc{\g}{\mathfrak g}
\nc{\LT}{\mathfrak t}

\nc{\LTl}{\mathfrak t_{\lambda}}
\nc{\LtG}{\tilde{\mathfrak g}}
\nc{\LG}{\mathfrak g}

\nc{\LGL}{\mathfrak {gl}}
\nc{\fM}{\mathfrak M}

\newcommand{\tM}{\widetilde{\mathcal{M}}}

\newcommand{\BFN}{\mathsf{BFN}}

\newcommand{\M}{\mathcal{M}}
\nc{\bM}{\mathbf M}
\nc{\bR}{\mathbf R}
\nc{\Bm}{\mathbf m}
\nc{\Bn}{\mathbf n}
\nc{\bS}{\mathbf S}
\nc{\bT}{\mathbf T}
\nc{\bU}{\mathbf U}
\nc{\bV}{\mathbf V}
\nc{\bi}{\mathbf i}
\nc{\bp}{\mathbf p}
\nc{\barQ}{\bar{Q}}
\nc{\barP}{\bar{P}}
\nc{\barX}{\bar{X}}
\nc{\hsigma}{\hat{\sigma}}
\nc{\TL}{\tilde{\mathscr{T}}_{\mathcal{L}}}
\nc{\bs}{\mathbf s}
\nc{\wtlev}{n}
\nc{\C}{\mathbb C}
\nc{\Sym}{\operatorname{Sym}}
\nc{\acham}{\eta}
\nc{\tU}{\mathcal{U}}

\nc{\PolKLR}{\mathsf{Pol}}
\nc{\BY}{\mathbf{Y}}
\nc{\longi}{{\boldsymbol{\ell}}}
\nc{\red}{\operatorname{red}}
\nc{\ind}{\operatorname{ind}}
\nc{\yz}{z}
\nc{\YZ}{Z}
\nc{\Z}{\mathbb Z}
\nc{\R}{\mathbb R}
\nc{\N}{\mathbb N}
\nc{\B}{\mathcal B}
\nc{\cE}{\mathcal E}
\nc{\cF}{\mathcal F}
\nc{\fB}{\mathfrak B}
\nc{\con}{\sim}
\nc{\indices}{\Sigma}
\nc{\pgl}{\mathfrak{pgl}}
\nc{\ev}{\mathsf{ev}}
\nc{\Hom}{\operatorname{Hom}}
\nc{\End}{\operatorname{End}}
\nc{\res}{\operatorname{res}}
\nc{\al}{\alpha}
\nc{\Stein}{\mathbb{X}}
\nc{\pStein}{\mathbb{Y}}
\nc{\vp}{\varphi}
\nc{\Cth}{S_h}
\nc{\cO}{\mathcal{O}}
\nc{\fg}{\mathfrak{g}}
\nc{\one}{\mathbf{1}}
\nc{\bb}{\mathbf{b}}
\nc{\ext}{\operatorname{Ext}}
\nc{\out}{\operatorname{out}}
\nc{\FY}{FY}
\nc{\ep}{\epsilon}
\nc{\bz}{{\mathbf z}}
\nc{\inn}{\operatorname{in}}
\nc{\BK}{{\reflectbox{\rm R}}}
\nc{\Bi}{\mathbf{i}}
\nc{\Ba}{\mathbf{a}}
\nc{\Bj}{\mathbf{j}}
\nc{\Wei}{\EuScript{W}}
\nc{\Bb}{\mathbf{b}}
\nc{\Bnu}{{\boldsymbol{\nu}}}
\nc{\quiver}{I}
\nc{\tGamma}{\tilde{\Gamma}}
\nc{\tGammabR}{\tGamma_{\bR}}
\nc{\GammabR}{\Gamma_{\bR}}
\nc{\diam}{\diamond}
\nc{\la}{\lambda}
\nc{\Yml}{Y_\mu^\lambda}
\nc{\FYml}{FY_\mu^\lambda}
\nc{\bgam}{{\boldsymbol{\gamma}}}
\nc{\blam}{{\boldsymbol{\lambda}}}
\nc{\gr}{\operatorname{gr}}
\nc{\Spec}{\operatorname{Spec}}
\nc{\Stendhal}{Stendhal\xspace}

\nc{\Tsetlin}{\foreignlanguage{russian}{Цетлин}\xspace}
\nc{\GT}{Gelfand-Tsetlin\xspace}
\nc{\GTc}{\mbox{\rm\foreignlanguage{russian}{ГЦ}}}
\nc{\MaxSpec}{\operatorname{MaxSpec}}
\nc{\Cartan}{\C[H_\bullet^{(\bullet)}]}
\nc{\tmetric}{\mathscr{\tilde T}}
\nc{\metric}{\mathscr{T}}
\nc{\pmmetric}{{}_{\pm}\mathscr{T}}
\nc{\pmetric}{{}_{+}\mathscr{T}}
\nc{\mmetric}{{}_{-}\mathscr{T}}
\nc{\Pol}{\mathsf{Pol}}
\nc{\hh}{h}
\nc{\wtmodY}{{Y^\la_\mu\operatorname{-wtmod}}}
\nc{\wtmodFY}{{FY^\la_\mu\operatorname{-wtmod}}}
\nc{\wtmodBK}{{\BK\operatorname{-wtmod}}}
\nc{\fdFY}{{FY^\la_\mu\operatorname{-mod}_{\operatorname{fd}}}}
\nc{\OFY}{{FY^\la_\mu{\text{-}\cO}}}
\nc{\fdY}{{Y^\la_\mu\operatorname{-mod}_{\operatorname{fd}}}}
\nc{\OY}{{Y^\la_\mu{\text{-}\cO}}}

\nc{\yMon}{\mathsf{a}}
\nc{\zMon}{\mathsf{b}}
\nc{\GL}{\operatorname{GL}}
\nc{\PGL}{\operatorname{PGL}}
\nc{\supp}{\operatorname{supp}}
\nc{\calL}{\mathcal{L}}
\nc{\calK}{\mathcal{K}}
\nc{\calF}{\mathcal{F}}
\nc{\mla}{\mathfrak{m}}
\nc{\nla}{\mathfrak{n}}

    \newcommand{\Gm}{\mathbb{G}_m}

\newcommand{\arxiv}[1]{\href{http://arxiv.org/abs/#1}{\tt arXiv:\nolinkurl{#1}}}

\nc{\Gr}{\mathsf{Gr}}
\nc{\Grlmbar}{\Gr^{\overline{\lambda}}_\mu}
\nc{\excise}[1]{}

\newcommand{\ab}{\operatorname{ab}}

\newcommand{\bfN}{\mathbf{N}}

    \newcommand{\tG}{\tilde{G}}
     
     \newcommand{\Tvee}{T^{\vee}}

\newcommand{\SymtW}{R^W}
\newcommand{\bGl}{\bar{G}_{\lambda}}
\newcommand{\ints}{\varrho}
\newcommand{\Higgs}{\mathsf{Higgs}}

\newcommand{\base}[1]{\mathcal{B}_{#1}}

\newcommand{\Leaf}[1]{\operatorname{Leaf}(#1)}
\newcommand{\CH}{\operatorname{CH}}

\newcommand{\Aone}{\mathbb{A}^1}

 \usetikzlibrary{decorations.pathmorphing,backgrounds,decorations.markings,babel,patterns,patterns.meta}
 
\title{Symplectic leaves of Coulomb branches}

\author{Ben Webster}
\address{B.~Webster: Department of Pure Mathematics, University of Waterloo \&
Perimeter Institute for Theoretical Physics, Canada}
\email{ben.webster@uwaterloo.ca}

\newcommand{\fgl}{{\fg_{\lambda}}}
\begin{document}
\ifanindex
\else
\newcommand{\notation}[2]{}
\fi
\begin{abstract}
Coulomb branches of 3-dimensional $\mathcal{N}=4$ gauge theories, as defined by Braver\-man--Finkelberg--Nakajima, are symplectic singularities, and so have finitely many symplectic leaves.
Using a local description of these varieties, we reduce the classification of the symplectic leaves of rational Coulomb branches to that of the zero-dimensional leaves of certain smaller Coulomb branches, and identify their transverse slices with slices in these smaller Coulomb branches.
We apply this to quiver gauge theories, including those of affine type A, and give preliminary results relating these slices to leaves of Higgs branches.
\end{abstract}

\maketitle

\section{Introduction}
\label{sec:introduction}

Let $G$ be a reductive complex algebraic group, and $\bfN$ a representation of $G$. We assume that $G$ is connected and write $T$ for a maximal torus, $\LT$ for its Lie algebra and $W$ for its Weyl group.
In \cite{BFN}, Braverman, Finkelberg, and Nakajima define a space $\mathcal{R}_{G,\bfN}$ whose equivariant Borel--Moore homology $H^{G}_*(\mathcal{R}_{G,\bfN})$ carries the structure of a commutative algebra under convolution, and they define the Coulomb branch $\M(G,\bfN)$ to be the spectrum of this algebra.  These varieties also have $K$-theoretic and elliptic counterparts discussed in \cite{websterGeometryCoulomb2026} as well as many earlier papers.  Here, we focus on the ``rational'' case using usual Borel--Moore homology.

By \cite{bellamyCoulombBranches2023}, Coulomb branches are symplectic singularities and hence have finitely many symplectic leaves.
Our main focus in this paper will be understanding the indexing set and geometry of these leaves.

In physics, symplectic leaves of the Coulomb branch, thought of as a component of the moduli space of vacua, are interpreted as phases of the corresponding theory \cite{bourgetDecayFission2024}.
There are mathematical classifications for quiver gauge theories of finite ADE and affine type A \cite{nakajimaCherkisBow2017,muthiahSymplecticLeaves2023}, but little is known outside the quiver case.
We reduce this question to the zero-dimensional leaves of smaller Coulomb branches. The same principles apply in the $K$-theoretic and elliptic settings and with symmetrizers, but we have not found as elegant a description of the leaves there.
The main tool is the local description of Coulomb branches from \cite{websterGeometryCoulomb2026}: over a neighborhood of the image of a point $\lambda\in\LT$ in $\LT/W$, the Coulomb branch $\M(G,\bfN)$ is \'etale locally isomorphic, as a Poisson variety, to the Coulomb branch $\M(\Gl,\Nl)$ of the centralizer $\Gl$ of $\lambda$ acting on the subspace $\Nl$ of $\bfN$ annihilated by $\lambda$ (\cref{lem:slice-ours}).

For the rest of the introduction, we assume we are in the symmetrizer-free case (that is, precisely the setting of \cite{BFN}).
Now let $L$ be a symplectic leaf of the rational Coulomb branch $\M(G,\bfN)$.
Write $U_L$ for the closure of its image under the integrable-system map $\M(G,\bfN)\to\LT/W$.
We prove that every such image comes from a {\bf flat} of the weight hyperplane arrangement in $\LT$, that is, an intersection of hyperplanes defined by weights of $\bfN$; see \cref{subsec:leaves-and-flats} for details.
If $\lambda\in \LT$ is generic in a flat $U_{\lambda}$, then the weights that vanish on $U_{\lambda}$ are precisely the weights of the subspace $\Nl$ of $\bfN$ annihilated by $\lambda$.
Our description therefore depends fundamentally on $\Nl$ viewed as a representation of the centralizer $\Gl=C_G(\lambda)$.
Let $\Gl^0$ be the identity component of the kernel of the action of $\Gl$ on $\Nl$, and let $\Gl^1=\Gl/\Gl^0$.
Then $\Gl^1$ acts almost faithfully on $\Nl$, by which we mean that the kernel is finite.
In this notation, $\LTl^0$, the Lie algebra of $\Gl^0\cap T$, is the flat $U_{\lambda}$ itself.
\notation{$U_L$}{Closure of the image in $\LT/W$ of a symplectic leaf $L$}
\notation{$\Nl$}{The subspace of $\bfN$ annihilated by $\lambda\in\LT$}
\notation{$\LTl^0$}{Lie algebra of $\Gl^0\cap T$; the flat in which $\lambda$ is generic}
\notation{$\Gl, \Gl^0,\Gl^1$}{The centralizer of $\lambda$ in $G$, the identity component of its kernel on $\Nl$, and the quotient acting almost faithfully on $\Nl$}

The leaves lying over a flat are then controlled by the Coulomb branch $\M(\Gl^1, \Nl)$.
The most important case is when the pair $(\Gl^1,\Nl)$ is good, that is, when $\M(\Gl^1,\Nl)$ has no non-constant functions of degree at most $1$; note that we grade by twice the conformal dimension, so that linear functions on $\LT$ have degree $2$ (see \cref{def:good}).  In this case, the natural $\Gm$-action contracts $\M(\Gl^1,\Nl)$ to a single point, which is a symplectic leaf.
\begin{itheorem}[\cref{thm:leaf-bijection,cor:slice-to-leaf}]
	\label{ith:main}
    If the pair $(\Gl^1,\Nl)$ is good, then there is a unique symplectic leaf whose image is dense in the image of the flat $\LTl^0$ in $\LT/W$.
    The transverse slice to this leaf is isomorphic to $\M(\Gl^1, \Nl)$.
    On the other hand, if $\M(\Gl^1,\Nl)$ has no zero-dimensional leaves, then there are no symplectic leaves whose image is dense in the image of $\LTl^0$.
\end{itheorem}
In the terminology of \cite{gaiottoSDualityBoundary2009}, a pair that is not good is {\bf ugly} if the natural $\Gm$-action still contracts its Coulomb branch to a point, so that there are non-constant functions of degree $1$, and {\bf bad} otherwise.
In general, \cref{thm:leaf-bijection} parametrizes the leaves whose image is dense in the image of $\LTl^0$ by orbits of a finite group on the zero-dimensional leaves of $\M(\Gl^1,\Nl)$.
If $(\Gl^1,\Nl)$ is ugly, then $\M(\Gl^1,\Nl)$ has no zero-dimensional leaves, by a positivity result of Klyuev for the sphere trace (\cref{lem:sphere-positive,thm:ugly-splitting}), and hence $\M(G,\bfN)$ has no leaves whose image is dense in the image of $\LTl^0$; if it is bad, there may or may not be such leaves, and examples of bad theories with zero-dimensional leaves are given in \cref{ex:bad,ex:SL2-flavours}.

Although this picture still needs further development, in \cref{subsec:Higgs-comparison} we give preliminary results relating slices in Coulomb branches to leaves in Higgs branches, making precise some of the proposals in \cite{nakajimaQuestionsProvisional2015}.

\Cref{sec:background} recalls the Coulomb branch and its local models from \cite{websterGeometryCoulomb2026} and proves two preparatory results, on unfaithful representations and on Poisson brackets of monopole operators.
\Cref{sec:slices-and-leaves} proves \cref{ith:main}, treats good, ugly and bad theories, and compares slices with Higgs branches.
\Cref{sec:quiver-varieties} applies the results to quiver gauge theories, including affine type A and the decay and fission of \cite{bourgetDecayFission2024}.
\Cref{app:unit-bracket} gives a Poisson bracket computation needed to prove \cref{cor:no-zero-dim-leaves-bad}.

\begin{Remark}[Split from \cite{websterGeometryCoulomb2026}]
This paper was posted to the arXiv originally as a section of \cite{websterGeometryCoulomb2026}.  In the revision process, I decided in the interest of length it would be better to split the paper in two.
\end{Remark}

\section*{Acknowledgements}

{\emergencystretch=1em Many thanks for useful conversations to Antoine Bourget, Marcus Sperling, Amihay Hanany, Alex Weekes,  Hiraku Nakajima, Dinakar Muthiah, Gwyn Bellamy, Travis Schedler, and Vasily Krylov.\par}

This work is supported by Discovery Grant RGPIN-2024-03760 from the Natural Sciences and Engineering Research Council of Canada.
This research was also supported by Perimeter Institute for Theoretical Physics.
Research at Perimeter Institute is supported in part by the Government of Canada through the Department of Innovation, Science and Economic Development and by the Province of Ontario through the Ministry of Colleges and Universities.

Claude Opus and Fable and ChatGPT Astra were used in the preparation of this revision: for proofreading, checking computations, cross-references and citations, and assisting with the correction of mistakes in earlier versions of \cite{websterGeometryCoulomb2026} and in the drafting of Appendix A.
The author is responsible for the contents of the paper.

\section{Preliminaries}\label{sec:background}

\subsection{Coulomb branches}\label{subsec:background-Coulomb}
We work over $\C$ throughout.
Let $G$ be a connected reductive group with maximal torus $T$ and Weyl group $W$, let $\bfN$ be a representation of $G$, and let $\Tvee$ be the dual torus of $T$, so that $X^*(\Tvee)=X_*(T)$ and $X_*(\Tvee)=X^*(T)$.
\notation{$T,\Tvee$}{Maximal torus of $G$ and its dual torus}
We write $\M(G,\bfN)$ for the Coulomb branch of \cite{BFN}, the spectrum of the equivariant Borel--Moore homology $H_*^{G\llbracket t\rrbracket}(\mathcal{R}_{G,\bfN})$ of the variety of triples, with its convolution product, considered as a Poisson variety.\notation{$\M(G,\bfN)$}{The Coulomb branch; it is $\tM(G,G,\bfN)$ in \cite{websterGeometryCoulomb2026}}

We will also  consider the Coulomb branches with symmetrizers of Nakajima and Weekes \cite[\S C(ii)]{nakajimaCoulombBranches2021}, which depend on decompositions $G=\prod_k G_k$ and $\bfN=\bigoplus_q\bfN_q$ as recalled in \cite[Section~2.4.3]{websterGeometryCoulomb2026}; we again write $\M(G,\bfN)$ for these, with the Poisson structure of \cite[\S C(ii)]{nakajimaCoulombBranches2021}.
In some sections we work only in the symmetrizer-free setting, and we remark on how the results might change with symmetrizers.

We write $R=\Sym(\LT^*)=H^*_T(\mathrm{pt})$.\notation{$R$}{The ring $\Sym(\LT^*)=H^*_T(\mathrm{pt})$ of polynomial functions on $\LT$}
The subalgebra $H^*_G(\mathrm{pt})=R^W$ of $\C[\M(G,\bfN)]$ gives the integrable system $\ints\colon\M(G,\bfN)\to\LT/W$, and the localization theorem embeds $\C[\M(G,\bfN)]$ in $\C(\LT)[\Tvee]^W$ \cite[\S 5]{BFN}.\notation{$\ints$}{The integrable system $\M(G,\bfN)\to\LT/W$}
With symmetrizers, we write $\mathbf{s}\nu=(k\nu_k)_k$ for the rescaling of a coweight $\nu=(\nu_k)_k$ of $T$ from \cite[Section~2.4.3]{websterGeometryCoulomb2026}; in the symmetrizer-free case, $\mathbf{s}\nu=\nu$.\notation{$\mathbf{s}\nu$}{Coweight rescaled by the symmetrizers}
For $\nu\in X_*(T)$ and $f\in\C(\LT)$, the conventions of \cite[Sections~2.1.4 and~2.4.3]{websterGeometryCoulomb2026} and \cite[\S 5(ii)]{nakajimaCoulombBranches2021} give
\[
 \{e^\nu,f\}=
 \begin{cases}
    e^\nu\partial_\nu f & \text{in the ordinary case},\\
    e^\nu\partial_{\mathbf{s}\nu} f & \text{with symmetrizers}
 \end{cases}
 \qquad\text{in }\C(\LT)[\Tvee].
\]
For a dominant coweight $\mu$ and $g\in R^{W_\mu}$, where $W_\mu$ is the stabilizer of $\mu$ in $W$, we write $r_\mu(g)$ for a lift of the dressed monopole class in the coweight filtration of \cite[\S 6(i)]{BFN}, and $r_\mu=r_\mu(1)$.\notation{$r_{\mu}(g),r_{\mu}$}{Dressed monopole operator of a dominant coweight $\mu$ with dressing $g$, and $r_\mu=r_\mu(1)$}
By \cite[Theorems~2.38 and~2.45]{websterGeometryCoulomb2026}, $\M(G,\bfN)$ is the variety $\tM(G,G,\bfN)$ constructed there in the rational case, and we use the notation of \cite{websterGeometryCoulomb2026} in this case; in particular, $\base{T}=\LT$ and $\base{G}=\LT/W$.\notation{$\base{T},\base{G}$}{The bases $\LT$ and $\LT/W$ of the integrable system}

It is proven in \cite[Th.~1.1 \& Cor.~1.2]{bellamyCoulombBranches2023} that the BFN Coulomb branch has symplectic singularities and finitely many symplectic leaves, and the same holds with symmetrizers by \cite[Theorem~2.46]{websterGeometryCoulomb2026} and \cite[Th.~2.3]{kaledinSymplecticSingularities2006}.

\subsection{Local models}\label{subsec:local-models}
Fix $\lambda\in\LT$.
Let $\Gl=C_G(\lambda)$ be its centralizer, a Levi subgroup containing $T$, whose Weyl group $W_\lambda$ is the stabilizer of $\lambda$ in $W$, and let $\Nl\subset\bfN$ be the subspace annihilated by $\lambda$, the sum of the weight spaces for the weights vanishing on $\lambda$.
With symmetrizers, $\Gl=\prod_k(G_k)_\lambda$ and $\Nl=\bigoplus_q\bfN_q^{\lambda}$ inherit the decompositions.
\notation{$W_{\lambda}$}{Weyl group of $\Gl$, the stabilizer of $\lambda$ in $W$}

Let $\base{T,\lambda}\subset\LT$ be the complement of the hyperplanes $\ker\varphi$ and $\ker\alpha$ for the weights $\varphi$ of $\bfN$ and the roots $\alpha$ of $G$ that do not vanish on $\lambda$.
This open subset is $W_\lambda$-stable, and the stabilizer in $W$ of each of its points lies in $W_\lambda$ \cite[Remark~2.20]{websterGeometryCoulomb2026}, so the map from $\base{\Gl,\lambda}=\base{T,\lambda}/W_\lambda$ to $\LT/W$ is \'etale.
For a scheme $X$ over $\LT/W$ or $\LT/W_\lambda$, we write $X_{\base{\Gl,\lambda}}$ for its base change to $\base{\Gl,\lambda}$.
\notation{$\base{T,\lambda},\base{\Gl,\lambda}$}{Complement in $\LT$ of the hyperplanes of weights and roots not vanishing on $\lambda$, and its quotient by $W_{\lambda}$}

\begin{Lemma}\label{lem:slice-ours}
There is an isomorphism of Poisson varieties
\[\M(G,\bfN)_{\base{\Gl,\lambda}}\cong \M(\Gl,\Nl)_{\base{\Gl,\lambda}},\]
compatible with the embeddings of both coordinate rings in $\C(\LT)[\Tvee]$.
The same holds with symmetrizers.
\end{Lemma}
This is implicit in \cite{BFN}: it follows from a localization argument used in the proof of \cite[Th.~5.26]{BFN} and stated in the proof of \cite[Prop.~6.12]{BFN}.
For a full proof, see \cite[Lemma~2.21]{websterGeometryCoulomb2026}, which applies to $\M(G,\bfN)$ by \cite[Theorem~2.38]{websterGeometryCoulomb2026}, and with symmetrizers by \cite[Theorem~2.45]{websterGeometryCoulomb2026} and the remarks at the end of \cite[Section~2.4.3]{websterGeometryCoulomb2026}.

Since the isomorphism of \cref{lem:slice-ours} is Poisson, the resulting \'etale map from an open subset of $\M(\Gl,\Nl)$ to $\M(G,\bfN)$ carries each symplectic leaf into a leaf, and the preimage of a leaf is a union of leaves.

In \cref{sec:slices-and-leaves}, we use this to describe the leaves of $\M(G,\bfN)$ in terms of the zero-dimensional leaves of smaller Coulomb branches (\cref{thm:leaf-bijection}).
We begin with two preparatory steps: first we explain how passing from a possibly unfaithful action to an almost faithful one affects leaves, and then we record the monopole calculation that forces the image of a leaf to be a flat.
\subsection{Unfaithful representations}
\label{subsubsec:unfaithful}

In this subsection, assume that we are symmetrizer-free.
Most often, authors consider Coulomb branches attached to faithful representations, but useful information can also be gained from unfaithful ones.
Let $G^0$ be the identity component of the kernel of the action of $G$ on $\bfN$, and let $G^1=G/G^0$.
The remaining kernel $K$ of the induced action of $G^1$ on $\bfN$ is finite and central, making the action almost faithful.
By \cite[Lemma~2.28]{websterGeometryCoulomb2026}, $\M(G^1,\bfN)$ is the quotient of $\M(G^1/K,\bfN)$ by the action of $K^{\vee}$, which is not necessarily free and thus can affect the set of leaves.  
\begin{Example}
    If $G=\Gm$ and $\bfN$ is 1-dimensional with weight $n\geq 2$, then $K$ is the group of $n$-th roots of unity.
    The Coulomb branch $\M(G/K,\bfN)$ is $\mathbb{A}^2$, since $G/K$ acts with weight 1.
    The action of $K^{\vee}$ is the usual symplectic action of the $n$-th roots of unity on $\mathbb{A}^2$, so the quotient $\M(G,\bfN)$ is the $A_{n-1}$ surface singularity.
    In particular, $\M(G/K,\bfN)$ has one leaf, while $\M(G,\bfN)$ has two.
\end{Example}

Since $G$ is reductive, the extension $1\to G^0 \to G \to G^1\to 1$ splits after quotienting by a finite central subgroup: there is a central finite group $Z\subset G^0$ and a homomorphism $G\to \bar{G}^0=G^0/Z$ whose restriction to $G^0$ is the obvious quotient map.  
Indeed, $G^0$ is a connected normal subgroup of $G$, so there is a closed connected normal subgroup $H$ whose Lie algebra is an ideal complementary to that of $G^0$, so $G=G^0H$, $Z=G^0\cap H$ is finite and central, and the composition $G\to G/H\cong G^0/Z$ is the desired homomorphism.

Let $\bar{G}=G^1\times \bar{G}^0\cong G/Z$.  
\notation{$\bar{G}^0,\bar{G}$}{Central quotient of $G^0$ and the resulting quotient $\bar{G}=G^1\times \bar{G}^0$}\begin{Lemma}\label{lem:unfaithful}
    The Coulomb branch $\M(\bar{G},\bfN)\cong \M(G^1,\bfN)\times \M(\bar{G}^0,0)$ carries a free action of the Pontryagin dual $Z^{\vee}$ induced by actions on the two factors, and $\M(G,\bfN)$ is the quotient by this action.  
\end{Lemma}
\begin{proof}
The product decomposition arises from \cite[\S 3(vii)(a)]{BFN} and the action of $Z^{\vee}$ from \cite[\S 3(vii)(c)]{BFN}.
Since the map $\pi_1(\bar{G})\to Z$ is induced by maps on the two factors, the same is true for the induced action on $\M(\bar{G},\bfN)$.
 The action on $\M(\bar{G}^0,0)$, which is the universal centralizer in the Langlands dual $(\bar{G}^0)^{\vee}$ \cite[\S 3(x)(a)]{BFN}, is free, so the action on $\M(\bar{G},\bfN)$ is also free.
 
\end{proof}

\begin{Remark}
    This result is necessarily more complicated in the symmetrizer setting, since the kernel of the representation is not necessarily compatible with the product decomposition of the group.
    It seems quite likely that this is not a serious bar to extending the results of \cref{sec:slices-and-leaves} to the symmetrizer setting, but it seems that a more subtle analysis of the residual theory giving the slice is needed.
\end{Remark}

The smooth connected factor $\M(\bar G^0,0)$ is a single leaf. Thus every leaf of the product is $L\times\M(\bar G^0,0)$ for a leaf $L$ of $\M(G^1,\bfN)$, and the free quotient identifies precisely the leaves in each $Z^\vee$-orbit.
\begin{Corollary}\label{cor:unfaithful}
    The leaves of $\M(G,\bfN)$ are in bijection with $Z^{\vee}$-orbits on the leaves of $\M(G^1,\bfN)$.
\end{Corollary}
\subsection{A monopole calculation}\label{subsubsec:monopole-calculation}

To prove our desired leaf classification, we perform a small calculation of Poisson brackets with monopole operators in the associated graded space for the filtration by dominant coweights from \cite[\S 6(i)]{BFN}.
With symmetrizers, the same results hold, since \cite[\S 6(i)]{BFN} carries over (see the end of \cite[Section~2.4.3]{websterGeometryCoulomb2026}), once every directional derivative $\partial_\nu$ and every translation by $\nu$ is replaced by $\partial_{\mathbf{s}\nu}$ and translation by $\mathbf{s}\nu$.

In this filtration, the $\mu$-graded component $\gr_\mu$ of $\gr\C[\M(G,\bfN)]$ consists of exactly the monopole operators $r_{\mu}(g)$ with dressings $g\in R^{W_\mu}$ for $W_{\mu}$ the stabilizer of $\mu$ in $W$.
The Poisson bracket with $\SymtW$ preserves this filtration, and thus induces a Poisson bracket $\SymtW\otimes \gr_\mu\to \gr_\mu$.
More generally, the bracket of elements of filtered degrees $\mu$ and $\nu$ has filtered degree at most $\mu+\nu$, just as for the product, so $\gr\C[\M(G,\bfN)]$ inherits a Poisson bracket.
Note that the directional derivative $\partial_\mu$ in the $\mu$ direction, considered as a vector field on $\LT$, preserves the subalgebra $R^{W_\mu}$, since $W_\mu$ fixes $\mu$.

\begin{Lemma}\label{lem:monopole-bracket}
    For positive integers $m,m'$ and $f,g\in R^{W_\mu}$, we have, in $\gr\C[\M(G,\bfN)]$, 
    \begin{equation}\label{eq:monopole-bracket}
        \{r_{m\mu}(f),r_{m'\mu}(g)\}=r_{(m+m')\mu}((\partial_{m\mu} g)\cdot f-(\partial_{m'\mu} f)\cdot g).
    \end{equation}
\end{Lemma}

\begin{proof}
    This follows from the Atiyah--Bott localization formula for the monopole operator $r_{m\mu}(f)$, modulo lower order terms; see \cite[(6.3)]{BFN}.
The monopole operator, in its action on the GKLO representation (the embedding of the quantized Coulomb branch into $\hbar$-difference operators of \cite[Rem. 5.23]{BFN}, where $\delta_{\hbar\nu}$ denotes the translation $f(x)\mapsto f(x+\hbar\nu)$), is given by the symmetrization of a rational function times an $\hbar$-scaled difference operator for $m\mu$ (corresponding to the $T$-fixed point $t^{m\mu}$ under Atiyah--Bott), plus a sum of translations which are lower in Bruhat order.
Thus, we have 
    \[[r_{m\mu}(f), r_{m'\mu}(g)]=r_{(m+m')\mu}\big((\delta_{\hbar m\mu}g-g)\, f-(\delta_{\hbar m'\mu}f-f)\, g\big)\] plus lower order translations.
    This follows from the corrected form of \cite[Prop. 6.2]{BFN} for the quantized algebra, given in the erratum to \cite{BFN} printed at the end of the latest arXiv version \cite[Erratum (1)]{bravermanMathematicalDefinition2016}.

    Dividing by $\hbar$ and taking the semi-classical limit turns each difference $\delta_{\hbar\nu}h-h$ into the directional derivative $\partial_{\nu}h$, along $m\mu$ (on $g$) and $m'\mu$ (on $f$), yielding \cref{eq:monopole-bracket}.
\end{proof}
Let $I\subset \C[\M(G,\bfN)]$ be an ideal and $A=\C[\M(G,\bfN)]/I$ be the corresponding quotient.
The filtration by dominant coweights on $\C[\M(G,\bfN)]$ then induces a filtration on $A$ with associated graded $\gr A$.
For each dominant coweight $\mu$, taking the dressed monopole operators gives a map $\mathsf{r}_{\mu}\colon R^{W_\mu}\to \gr A$, sending $g$ to the image of $r_\mu(g)$ in the $\mu$-graded piece of $\gr A$.

Let $J_\mu\subset R^{W_\mu}$ be the kernel of this map.
This is not obviously an ideal, but it is a $\SymtW$-submodule.
Since $W_{n\mu}=W_\mu$ for $n>0$, all the $J_{n\mu}$ lie in $R^{W_\mu}$,
and if $n>n'$, then $ R^{W_\mu}J_{n'\mu}\subset J_{n\mu}$, since by \cite[Prop. 6.2]{BFN} we have $r_{(n-n')\mu}(h)\,r_{n'\mu}(g)=r_{n\mu}(hg)$ in the associated graded, the structure constant being $1$ for coweights on a common ray.
Since $R^{W_\mu}$ is Noetherian, both as a ring and as a module over $\SymtW$, this implies that: 
\notation{$J_\mu,J^{\infty}_\mu$}{Kernel of $g\mapsto r_\mu(g)\in\gr A$, and the ideal $J_{n\mu}$ for $n\gg 0$}

\begin{Lemma}\label{lem:monopole-ideal}
For $n\gg 0$, the subspace $J_{n\mu}$ stabilizes to an ideal $J^{\infty}_\mu$ of $R^{W_\mu}$.
If $I$ is a Poisson ideal, then $V(J^{\infty}_\mu)$ is invariant under translation by $\mathbf{s}\mu$ in $\LT/W_{\mu}$.  
\end{Lemma}
\begin{proof}
    The first claim follows from Noetherianity as above: for $n\gg 0$, we have $J_{n\mu}=J_{(n+1)\mu}$, which implies that $R^{W_\mu}J_{n\mu}= J_{n\mu}$.

    For the second claim, note that if $I$ is a Poisson ideal, then $\{I,r_\mu\}\subset I$, and the Poisson bracket descends to $\gr A$.
    Taking $m=n$, $m'=1$ and $g=1$ in \cref{eq:monopole-bracket}, we have $\{r_{n\mu}(f), r_\mu\}= -r_{(n+1)\mu}(\partial_{\mathbf{s}\mu} f)$ for all $f\in R^{W_\mu}$ and $n\geq 1$.
    If $f\in J_{n\mu}$, then $r_{n\mu}(f)$ vanishes in $\gr A$, so its bracket with $r_\mu$ does too, and hence $\partial_{\mathbf{s}\mu} f\in J_{(n+1)\mu}$.
    Taking $n$ large, we find that if $f\in J^{\infty}_\mu$, then  $\partial_{\mathbf{s}\mu} f\in J^{\infty}_\mu$ as well.
    Since 
    \[f(x+t\mathbf{s}\mu)=\sum_{j\geq 0}\frac{t^j}{j!}(\partial_{\mathbf{s}\mu}^j f)(x)\]
    is a finite sum for polynomial $f$, every element of $J^{\infty}_\mu$ vanishes at $x+t\mathbf{s}\mu$ for all $t\in\C$ whenever $x$ lies over $V(J^{\infty}_\mu)$.
\end{proof}
\section{Slices and leaves}\label{sec:slices-and-leaves}
\subsection{Leaves and flats}
\label{subsec:leaves-and-flats}

Since $\M(G,\bfN)$ has finitely many symplectic leaves, the zero set of any prime Poisson ideal is an irreducible union of leaves and hence a leaf closure. Conversely, the ideal of every leaf closure is a prime Poisson ideal.
For a leaf $L$, let $I$ be the ideal of $\overline L$, put $A=\C[\M(G,\bfN)]/I$ and $I_0=I\cap\SymtW$, and write
\[
U_L=\overline{\ints(L)}=V(I_0)\subset\LT/W,\qquad d=\dim U_L.
\]

As in \cite[Section~2.1]{websterGeometryCoulomb2026}, we enumerate the lines $\ell_i$ in $X^*(T)\otimes \mathbb{Q}$ spanned by the restrictions to $T$ of the weights of $\bfN$.
Let $\ell_i^{\perp}$ be the corresponding hyperplanes in $\base{T}=\LT$.
\begin{Definition}\label{def:flat}
    A {\bf flat} of the weight hyperplane arrangement in $\LT$ is a subspace defined as the intersection of a subset of the hyperplanes $\ell_i^{\perp}$, including $\LT$ itself, the intersection of the empty set of hyperplanes.
\end{Definition}
Note that we have {\it not} included the root hyperplanes in this definition.
While the fiber of $\ints$ can change over these hyperplanes, we will see in \cref{lem:leaf-gives-flat} that this never happens in a way that leads to a new leaf.
In the symmetrizer-free setting, the discussion before \cref{cor:unfaithful} establishes the key observation: if the action of $G$ on $\bfN$ is not almost faithful, then every leaf has dimension at least $2\operatorname{rank}G^0>0$, so there are no zero-dimensional leaves.
The next lemma shows that the closure of the image of every leaf is the image of a flat.
\begin{Lemma}\label{lem:leaf-gives-flat}
    Assume that we are symmetrizer-free.
    Given a Poisson prime ideal $I$, the subvariety $V(I_0)$ is the image in $\LT/W$ of a $d$-dimensional flat of $\LT$ and $\dim V(I)=2d$.
\end{Lemma}

\begin{proof}
{\bf Reduction to central $\lambda$:} Let $\tilde V$ be an irreducible component of the preimage of $V(I_0)$ in $\LT$, and let $\lambda$ be a generic point of $\tilde V$.
By \cref{lem:slice-ours}, we may replace $G$ with $\Gl$ and $\bfN$ with $\Nl$, and thereby assume that $\lambda$ is central in $G$ and acts trivially on $\bfN$.
As before, let $\Gl^0$ be the identity component of the kernel of the action of $\Gl$ on $\Nl$, and let $d'$ be the rank of $\Gl^0$.
Equivalently, $d'$ is the dimension of the smallest flat $U_\lambda=\LTl^0$ containing $\lambda$.\notation{$U_\lambda$}{The smallest flat containing $\lambda$}  Since $\lambda$ is generic in $\tilde V$, every hyperplane $\ell_i^{\perp}$ containing $\lambda$ contains $\tilde V$, so $\tilde V\subset U_\lambda$ and the image of $U_\lambda$ in $\LT/W_{\lambda}$ contains $V(I_0)$; thus $d=\dim V(I_0)\leq d'$.

{\bf Nilpotent monopole operators:} For $f\in I_0$ and $\mu$ a dominant coweight of $\Gl$, we have $r_{n\mu}(fg)=f\,r_{n\mu}(g)=0$ in $\gr A$, so $I_0R^{W_\mu}\subset J_{n\mu}$ for all $n$, and $V(J_{\mu}^{\infty})$ lies over $V(I_0)$; hence its preimage in $\LT$ lies in $U_\lambda$, which is $W_\lambda$-stable since $\Gl^0$ is normal in $\Gl$.
By \cref{lem:monopole-ideal}, $V(J_{\mu}^{\infty})$ is invariant under translation by $\mathbf{s}\mu$, so if $\mathbf{s}\mu\notin U_\lambda$, this is only possible if $V(J_{\mu}^{\infty})$ is empty, that is, $r_{n\mu}(g)=0$ in $\gr A$ for $n\gg 0$ and all $g$.
Since $r_{\mu}(g)^n=r_{n\mu}(g^n)$ in the associated graded by \cite[Prop. 6.2]{BFN}, the dressed monopole operators $r_{\mu}(g)$ with $\mathbf{s}\mu\notin U_\lambda$ are nilpotent in $\gr A$.
Thus $(\gr A)_{\mathrm{red}}$ is generated over $R^{W_\lambda}/I_0$ by the operators $r_{\mu}(g)$ with $\mathbf{s}\mu\in U_\lambda$.

{\bf Upper bound on dimensions:} Each $\gr_{\mu}A$ is a quotient of $R^{W_\mu}$, which is free of rank $|W_\lambda/W_\mu|\leq|W_\lambda|$ over $R^{W_\lambda}$, while the dominant coweights $\mu$ with $\mathbf{s}\mu\in U_\lambda$ form a monoid of rank $\leq d'$; so $\dim\gr A\leq d+d'$.
Now filter $A$ by the height $\langle\mu,2\rho\rangle$, where $\rho$ is the half-sum of the positive roots of $\Gl$. Strict dominance lowers height, so summing the maps from the dominance-graded pieces of each height gives a surjection $\gr A\twoheadrightarrow\gr_{\mathrm{ht}} A$.
The Rees algebra of the height filtration gives $\dim V(I)=\dim A=\dim\gr_{\mathrm{ht}} A\leq\dim\gr A\leq d+d'$.

{\bf Lower bound on dimensions:} By the observation before the lemma, applied to $(\Gl,\Nl)$, every leaf of $\M(\Gl,\Nl)$ has dimension at least $2\operatorname{rank}\Gl^0=2d'$; applying this to the leaf dense in $V(I)$ gives $\dim V(I)\geq 2d'$.

The bounds $2d'\leq\dim V(I)\leq d+d'$ and $d\leq d'$ force $d=d'$ and $\dim V(I)=2d$. Thus $V(I_0)$ is the image of $U_\lambda$, since it is a closed subset of the same dimension in that irreducible image.
\end{proof}
Without the symmetrizer-free assumption, the steps of the proof up to the upper bound on dimensions still show that $V(I_0)$ is contained in the image of the flat $U_\lambda$ and that $\dim V(I)\leq\dim V(I_0)+\dim U_\lambda$.
\subsection{Analysis of generic fibers}\label{subsec:generic-fibers}

It remains to determine the leaves $L$ with $U_L=U$ for each $W$-orbit of flats. Let $U$ be the image in $\LT/W$ of a flat $U_\lambda\subset\LT$, and take $\lambda$ to be the generic point of $U_\lambda$, or a closed point of $U_\lambda$ lying on no weight or root hyperplane that does not contain $U_\lambda$; thus $U_\lambda=\LTl^0$.
Then $\Gl=C_G(\lambda)=C_G(U_\lambda)$. Its Weyl group $W_\lambda$ is the pointwise stabilizer of $U_\lambda$, hence normal in the setwise stabilizer $\Gamma_\lambda\subset W$.
By \cref{lem:slice-ours}, the base change of $\M(G,\bfN)$ to $\base{\Gl,\lambda}$ is isomorphic to that of $\M(\Gl,\Nl)$ to the same open set.
If $w\notin\Gamma_{\lambda}$, then $wU_{\lambda}$ lies in one of the weight hyperplanes removed from $\base{T,\lambda}$, so the preimage of $U$ in $\base{\Gl,\lambda}$ is the open part $(U_{\lambda}\cap\base{T,\lambda})/W_{\lambda}$ of $U_{\lambda}/W_{\lambda}$.  
Thus, if $L$ is a leaf with $U_L=U$, then its closure $\bar L$ is the closure of the image of a leaf $L'$ of $\M(\Gl,\Nl)$ with $U_{L'}=U_{\lambda}/W_{\lambda}$, or rather of the part of $L'$ lying over $\base{\Gl,\lambda}$.  
This set of leaves in $\M(\Gl,\Nl)$ carries an action of $\bar{\Gamma}_{\lambda}:=\Gamma_{\lambda}/W_{\lambda}$, induced by the action of $W$ on $\M(T,\bfN)$; two such leaves have the same image in $\M(G,\bfN)$ if and only if they lie in the same $\bar{\Gamma}_{\lambda}$-orbit.  
The group $\bar{\Gamma}_{\lambda}$ is also the Galois group of the generic cover $U_{\lambda}/W_{\lambda} \to U$.
Thus, we have:
\notation{$\Gamma_{\lambda},\bar{\Gamma}_{\lambda}$}{Stabilizer of $U_\lambda\subset \LT$ in $W$, and the quotient $\bar{\Gamma}_{\lambda}=\Gamma_{\lambda}/W_{\lambda}$}\begin{Lemma}\label{lem:leaf-from-Levi}
    The set of leaves $L$ of $\M(G,\bfN)$ such that $U_L=U$ is the quotient of the set of leaves $L'$ of $\M(\Gl,\Nl)$ such that $U_{L'}=U_{\lambda}/W_{\lambda}$ by the action of $\bar{\Gamma}_{\lambda}$.
\end{Lemma} 

The leaves of $\M(\Gl^1,\Nl)$ are particularly simple to describe when $(\Gl^1,\Nl)$ is good in the usual sense of the literature:
\begin{Definition}\label{def:good}
Recall that $\M(G,\bfN)$ is called {\bf good} \cite[\S 2.4]{gaiottoSDualityBoundary2009} if the space of functions of degree $\leq 1$ on $\M(G,\bfN)$ is precisely the scalars; here and below, degrees are twice conformal dimensions, that is, in the grading $2\Delta$ of \cite[(2.10)]{BFN}, with $\deg \LT^*=2$; this is the homological grading shifted on each component of the space of triples, as in \cite[Rem.~2.8(2)]{BFN}.
We call $U$ {\bf good} if the Coulomb branch $\M(\Gl^1,\Nl)$ is good in the usual sense, and call a leaf $L$ {\bf good} if $U_L$ is good.
\end{Definition}
If $U$ is good, then $\M(\Gl^1,\Nl)$ has a unique zero-dimensional leaf.
Indeed, every non-constant homogeneous function on $\M(\Gl^1,\Nl)$ has degree at least $2$ and the Poisson bracket has degree $-2$, so the maximal ideal $\mathfrak m$ of the cone point satisfies $\{\mathfrak m,\mathfrak m\}\subset\mathfrak m$, and the cone point is a leaf.
Conversely, every zero-dimensional leaf is the cone point: the contracting $\Gm$-action must fix each zero-dimensional leaf, and its only fixed point is the cone point.

\begin{Lemma}\label{lem:closure-relation}
    Let $L$ be a leaf with $U_L=U$, and let $L'$ be another leaf.
    \begin{enumerate}
        \item $L\subset \overline{L'}$ if and only if the corresponding closure relation holds with at least one choice of preimages in $\M(\Gl,\Nl)$. In particular, if $L\subset \overline{L'}$, then $U\subset U_{L'}$.
        \item If we are symmetrizer-free and $U$ is good, then conversely $L\subset \overline{L'}$ whenever $U\subset U_{L'}$.
    \end{enumerate}
\end{Lemma}
\begin{proof}
(1) Let $\M^{\circ}\subset \M(G,\bfN)$ be the preimage of the image of $\base{\Gl,\lambda}$ in $\base{G}$.
Since $\ints(L)$ is dense in $U$, it meets this open image, so $L\cap \M^{\circ}$ is a non-empty open subset of $L$; thus it is dense in $L$, and $L\subset \overline{L'}$ if and only if $L\cap \M^{\circ}\subset \overline{L'}\cap \M^{\circ}$.
Since \'etale maps are open, taking closures commutes with taking preimages, so this can be checked on the \'etale chart of \cref{lem:slice-ours}, where $L\cap \M^{\circ}$ and $L'\cap \M^{\circ}$ are unions of images of leaves of $\M(\Gl,\Nl)$.

(2) Apply \cref{lem:unfaithful} to $(\Gl,\Nl)$, and write $\bGl=\Gl^1\times\bGl^0$ for the resulting quotient of $\Gl$.
By the discussion after \cref{lem:unfaithful}, the leaves of $\M(\Gl,\Nl)$ are the images of the products $L''\times\M(\bGl^0,0)$ for leaves $L''$ of $\M(\Gl^1,\Nl)$.
By \cref{lem:leaf-gives-flat} applied to $(\Gl^1,\Nl)$, such a leaf lies over exactly $U_{\lambda}/W_{\lambda}$ only if $L''$ is zero-dimensional, and then $L''$ is the cone point $p$, since $U$ is good.
So every preimage of $L$ in $\M(\Gl,\Nl)$ is the image of $\{p\}\times\M(\bGl^0,0)$.
Now suppose that $U\subset U_{L'}$.
Since $\ints(L')$ is dense in $U_{L'}$, the leaf $L'$ meets $\M^{\circ}$, so it has a preimage, the image of $L''\times\M(\bGl^0,0)$ for some leaf $L''$ of $\M(\Gl^1,\Nl)$.
The contracting $\Gm$-action on $\M(\Gl^1,\Nl)$ rescales the Poisson bracket, so it preserves each leaf; thus $p\in\overline{L''}$, and $L\subset \overline{L'}$ by (1).
\end{proof}

Now, we assume that we are symmetrizer-free.
In order to understand the leaves of $\M(\Gl,\Nl)$, we can apply \cref{cor:unfaithful} to the action of $\Gl$ on $\Nl$.
Just as in \cref{subsubsec:unfaithful}, we can choose a finite central subgroup $Z\subset \Gl^0$ such that the quotient $\bGl=\Gl/Z$ is a product $\Gl^1\times \bGl^0$ and find that \[\M(\bGl,\Nl)\cong \M(\Gl^1,\Nl)\times \M(\bGl^0,0)\] carries a free action of $Z^{\vee}$ such that $\M(\Gl,\Nl)$ is the quotient by this action.
This choice can be made $\Gamma_{\lambda}$-stable: fixing a projection $\fgl\to\fgl^0$ onto the Lie algebra of $\Gl^0$ along a complementary ideal that is the Lie algebra of a closed subgroup, chosen invariant under the lifts of $\Gamma_{\lambda}$ to $N_G(T)$, we can take $\bGl^0$ to be the quotient of $\Gl^0$ whose cocharacter lattice is the image of $X_*(T)$ under this projection.
Lifts of elements of $W_{\lambda}$ can be taken in $\Gl$, where they act trivially on the central subgroup $Z$, so the action of $\Gamma_{\lambda}$ on $Z$ factors through $\bar{\Gamma}_{\lambda}$.  
\notation{$\bGl$}{Quotient $\bGl= \Gl^1\times \bGl^0$ of $\Gl$ splitting off the almost-faithful factor}

The induced action of $\bar\Gamma_\lambda$ on $Z^\vee$ gives a finite group $Z^\vee\rtimes\bar\Gamma_\lambda$ acting on $\M(\bGl,\Nl)$. It preserves the product decomposition and hence acts on $\M(\Gl^1,\Nl)$.
\begin{Theorem}\label{thm:leaf-bijection} Assume that we are symmetrizer-free.
    \begin{enumerate}
        \item The leaves $L$ such that $U_L = U$ are in canonical bijection with $Z^{\vee}\rtimes \bar{\Gamma}_{\lambda}$-orbits on the zero-dimensional leaves of $\M(\Gl^1,\Nl)$.
        \item The closure of another leaf $L'$ contains $L$ if and only if the same holds for at least one choice of preimages in $\M(\Gl^1,\Nl)$.
    \end{enumerate}
    In particular, if $U$ is good, then there is a unique leaf $L$ with $U_L = U$.  
\end{Theorem}
\begin{proof}
    (1) By \cref{lem:unfaithful}, the leaves of $\M(\bGl,\Nl)$ are the products $L''\times \M(\bGl^0,0)$ for leaves $L''$ of $\M(\Gl^1,\Nl)$.
    By \cref{lem:leaf-gives-flat} applied to $(\Gl^1,\Nl)$, the image of $L''$ is a point exactly when $\dim L''=0$.
    Thus the leaf $L''\times \M(\bGl^0,0)$ lies over exactly $U_{\lambda}/W_{\lambda}$ if and only if $L''$ is zero-dimensional.
    Since the action of $Z^{\vee}$ on $\M(\bGl^0,0)$ is free, the leaves $L'$ of $\M(\Gl,\Nl)$ with $U_{L'}=U_{\lambda}/W_{\lambda}$ are in bijection with $Z^{\vee}$-orbits on the zero-dimensional leaves of $\M(\Gl^1,\Nl)$.
    By \cref{lem:leaf-from-Levi}, the leaves of $\M(G,\bfN)$ with $U_L=U$ are the $\bar{\Gamma}_{\lambda}$-orbits on the set of these leaves $L'$.

    (2) This follows from \cref{lem:closure-relation}(1) and the description of the leaves of $\M(\bGl,\Nl)$ in (1).

    If $U$ is good, then $\M(\Gl^1,\Nl)$ has a unique zero-dimensional leaf, so (1) gives a unique leaf $L$.
\end{proof}

One of the most fundamental invariants of a leaf in a symplectic variety is the transverse slice  to the leaf;  there is a unique transverse Poisson germ which is the same at each point on the leaf.  We say that two leaves of potentially different symplectic varieties have the same transverse slice when these germs are isomorphic.  Of course, typically one identifies this by showing that after products with smooth varieties, points of the two leaves have isomorphic \'etale neighborhoods.
\begin{Corollary}\label{cor:slice-to-leaf}
    Assume that $(G,\bfN)$ is symmetrizer-free, and let $L$ be a leaf with $U_L=U$, corresponding as in \cref{thm:leaf-bijection} to a zero-dimensional leaf $p$ of $\M(\Gl^1,\Nl)$.
    The slice to $L$ in $\M(G,\bfN)$ is isomorphic to the slice to $p$ in $\M(\Gl^1,\Nl)$.
    In particular, if $U$ is good, then this slice is isomorphic to $\M(\Gl^1,\Nl)$.
\end{Corollary}

\begin{proof}
    The slice to $L$ is constant along $L$, so we may compute it at a point of $L$ lying over the image in $\LT/W$ of the generic point $\lambda$ of the flat $U_\lambda$.
    By \cref{lem:slice-ours}, $\M(G,\bfN)$ is \'etale locally isomorphic to $\M(\Gl,\Nl)$ near this point, and by \cref{lem:unfaithful}, $\M(\Gl,\Nl)$ is the quotient of $\M(\Gl^1,\Nl)\times \M(\bGl^0,0)$ by a free action of $Z^{\vee}$, so it is \'etale locally isomorphic to this product, with $L$ corresponding to $\{p\}\times \M(\bGl^0,0)$.
    Since $\M(\bGl^0,0)$ is smooth, the slice to $L$ is the slice to $p$ in $\M(\Gl^1,\Nl)$.
    If $U$ is good, then $p$ is the unique fixed point of the contracting $\Gm$-action on $\M(\Gl^1,\Nl)$; thus the slice to $L$ is the germ of the conical variety $\M(\Gl^1,\Nl)$ at its cone point.
\end{proof}

This gives a partial positive answer to \cite[Question 2.1(2)]{nakajimaQuestionsProvisional2015} concerning transverse slices.

\subsection{Good, ugly and bad theories}\label{subsec:good-ugly-bad}
Since the statements above are much simpler when $U$ is good, the next natural question is when $\M(G,\bfN)$ has zero-dimensional leaves, and in particular whether such leaves can exist when $\M(G,\bfN)$ is not good.
Following the standard terminology in the physics literature \cite{gaiottoSDualityBoundary2009}, we refine the notion of goodness to a trichotomy of theories into good (in the sense of \cref{def:good}), ugly, and bad; the latter two are defined as follows:
\begin{enumerate}
    \item We call $(G,\bfN)$ {\bf ugly} if the natural $\Gm$-action on $\M(G,\bfN)$ contracts to a fixed point, but $(G,\bfN)$ is not good, that is, there are non-constant functions of degree $1$.
    The Poisson bracket of two such functions is a constant, and if it is non-zero for some pair, the cone point is not a leaf.
    We show below that this pairing is non-degenerate using the positivity of the sphere trace (\cref{lem:sphere-positive}), so that an ugly theory has a unique lowest-dimensional leaf, isomorphic to the dual of the space of degree $1$ functions on $\M(G,\bfN)$ (physically, the degree-$1$ monopole operators are expected to flow to free twisted hypermultiplets \cite[\S 2.4.3]{gaiottoSDualityBoundary2009}; see also \cite[\S 2 and (5.5)]{cremonesiMonopoleOperators2014}).
    \item We call $(G,\bfN)$ {\bf bad} if the natural $\Gm$-action on $\M(G,\bfN)$ does not contract to a fixed point.
\end{enumerate}
Other related notions are:  we call $(G,\bfN)$ or the corresponding Coulomb branch {\bf conical} if it is good or ugly and {\bf weakly conical} if every point has a limit under the natural $\Gm$-action, but this fixed point is not necessarily unique.
These notions can be read off from the degrees of monopole operators, using the monopole formula for the Hilbert series \cite[\S 2, (2.4)--(2.5)]{cremonesiMonopoleOperators2014} (see \cite[Rem. 2.8(2)]{BFN} for its relation to the BFN construction):
\begin{enumerate}
    \item The theory $(G,\bfN)$ is good if and only if the Hilbert series for the $\Gm$-action on the Coulomb branch is well-defined and of the form $1+O(t^2)$, which is equivalent to the condition that the monopole operator of each non-trivial coweight has degree at least 2.
    \item The theory $(G,\bfN)$ is conical if and only if the Hilbert series for the $\Gm$-action on the Coulomb branch is well-defined and of the form $1+O(t)$, which is equivalent to the condition that the monopole operator of each non-trivial coweight has degree at least 1.
    \item The theory $(G,\bfN)$ is weakly conical if and only if every monopole operator has degree at least 0.
    It does not necessarily have a well-defined Hilbert series, since there could be infinitely many degree 0 monopole operators.
\end{enumerate}

\begin{Remark}\label{rem:semisimple-never-ugly}
The ugly case can only arise when $G$ has infinite center.
By the monopole formula \cite[\S 2]{cremonesiMonopoleOperators2014}, the degree of the monopole operator attached to a coweight $\nu$ is
\[\sum_{\varphi}|\varphi(\nu)|-\sum_{\alpha}|\alpha(\nu)|,\]
where the first sum runs over the weights of $\bfN$ with multiplicity and the second over all roots of $G$.
Since $|k|\equiv k\pmod 2$ for every integer $k$, and the roots come in pairs $\pm\alpha$, this degree is congruent modulo $2$ to $\sum_{\varphi}\varphi(\nu)=(\det\bfN)(\nu)$, where $\det\bfN\in X^*(G)$ is the determinant of the representation $\bfN$.
If $G$ is semi-simple, then $X^*(G)=0$, so every monopole operator has even degree, and $(G,\bfN)$ is either good or bad.
\end{Remark}

The two classifications above are not independent: since good and ugly theories are both conical by definition, and conical theories are automatically weakly conical, the only remaining distinction is whether a bad theory is weakly conical or not.
This nesting is summarized in the following diagram.
\begin{center}
\begin{tikzpicture}
\fill[pattern={Lines[angle=45,distance=10pt,line width=0.5pt]}, pattern color=black!55] (-5,-2.8) rectangle (5,3.3);
\draw[thick] (-5,-2.8) rectangle (5,3.3);
\draw[thick, pattern={Dots[radius=1pt,distance=16pt,yshift=4pt]}, pattern color=black!45] (-1.3,0) ellipse (3.3 and 2.4);
\draw[thick, fill=white] (-2.3,0) circle (1.35);
\draw[thick, fill=black!15] (-2.3,0) circle (1.35);
\draw (-2.3,-1.35) -- (-2.3,1.35);
\node[fill=white, inner sep=2pt] at (-1.3,2.85) {\textbf{weakly conical}};
\node[fill=white, inner sep=2pt] at (3.8,2.85) {\textbf{bad}};
\node[fill=white, inner sep=1pt] at (-2.3,1.7) {\textbf{conical}};
\node at (-2.9,0) {good};
\node at (-1.7,0) {ugly};
\end{tikzpicture}
\end{center}

Let $\EuScript{A}_{\hbar}=H_*^{G\llbracket t\rrbracket\rtimes\Gm}(\mathcal{R}_{G,\bfN})$ be the quantized Coulomb branch \cite{BFN}, where $\Gm$ acts by loop rotation, graded so that $\hbar$ has degree $2$ and $\EuScript{A}_{\hbar}/\hbar\EuScript{A}_{\hbar}\cong\C[\M(G,\bfN)]$ as graded algebras; the Poisson bracket of the images of $a,b\in\EuScript{A}_{\hbar}$ is the image of $\hbar^{-1}[a,b]$.
Let $\EuScript{A}=\EuScript{A}_{\hbar}/(\hbar-1)$\notation{$\EuScript{A}_{\hbar},\EuScript{A}$}{Quantized Coulomb branch, and its fibre at $\hbar=1$}, with the filtration $F_{\bullet}\EuScript{A}$ induced by the grading, and let $g$ be the parity automorphism of $\EuScript{A}$, which acts on the image of a homogeneous element of degree $d$ by $(-1)^d$.  Its eigenspaces $\EuScript{A}^{\mathrm{ev}}$ and $\EuScript{A}^{\mathrm{odd}}$ give a $\Z/2$-grading of $\EuScript{A}$.
Suppose now that $(G,\bfN)$ is conical.  Then the degree $1$ and $0$ subspaces of $\EuScript{A}_{\hbar}$ map injectively into both $\C[\M(G,\bfN)]$ and $\EuScript{A}$; we write $\EuScript{A}_1$ and $\EuScript{A}_0$ for their images in $\EuScript{A}$.  The degree 0 elements are just the scalars inside the two algebras, and we have an induced isomorphism of $\EuScript{A}_1$ to the subspace $V$ of degree $1$ functions on $\M(G,\bfN)$.

Furthermore, the isomorphism intertwines the maps
\[ [-,-]\colon \EuScript{A}_1\otimes \EuScript{A}_1\to \EuScript{A}_0 \quad\text{and}\quad \{-,-\}\colon V\otimes V\to \C[\M(G,\bfN)]_0=\C.\] This is an anti-symmetric bilinear form which we denote $\omega$.

A linear map $\mathrm{Tr}\colon\EuScript{A}\to\C$ is a \emph{$g$-twisted trace} if $\mathrm{Tr}(ab)=\mathrm{Tr}(b\,g(a))$ for all $a,b\in\EuScript{A}$.
For such $(G,\bfN)$, Klyuev \cite[Th.~4.3]{klyuevResidueConstruction2026}, using his description of the image of $\EuScript{A}$ under the abelianization map, constructs the \emph{sphere trace} $T_{\mathrm{sph}}$ of Gaiotto and Okazaki \cite[\S 2.6]{gaiottoSphereCorrelation2020}; for quiver gauge theories it was constructed earlier by Zhang \cite{zhangAnalyticalTraces2025}, as a matrix coefficient of an operator representation of $\EuScript{A}$.
It is a $g$-twisted trace on $\EuScript{A}$, given on $f\in H^*_G(\mathrm{pt})\subset\EuScript{A}$ by
\[T_{\mathrm{sph}}(f)=\int_{X_*(T)\otimes_{\Z}\R}f(ix)\,w_0(x)\,dx,\qquad w_0(x)=\frac{\prod_{\alpha>0}\sinh^2(\pi\alpha(x))}{\prod_{\varphi}\cosh(\pi\varphi(x))},\]
where $\varphi$ runs over the weights of $\bfN$ with multiplicity \cite[Def.~4.1]{klyuevResidueConstruction2026}.
Following \cite{etingofTwistedTraces2021,klyuevPositiveTraces2025a}, we say that a $g$-twisted trace $\mathrm{Tr}$ is \emph{positive} if there is a $\C$-antilinear automorphism $\rho$ of $\EuScript{A}$ with $\rho^2=g$ such that $\mathrm{Tr}(a\,\rho(a))>0$ for every non-zero $a\in\EuScript{A}$.

 \Cref{lem:sphere-positive} below expresses the unitarity of the superconformal field theory, seen through its one-dimensional topological sector on the three-sphere \cite{gaiottoSphereCorrelation2020,gaiottoSphereQuantization2025}.
    For quiver gauge theories, Zhang's construction \cite{zhangAnalyticalTraces2025} realizes $T_{\mathrm{sph}}(a)$, up to a positive scalar, as $\langle\Omega,\theta(a)\Omega\rangle$, for commuting holomorphic and antiholomorphic actions $\theta$ and $\bar\theta$ of $\EuScript{A}$ on a Hilbert space and a ground state $\Omega$ with $\theta(a)\Omega=\bar\theta(\tau(a))\Omega$ for an anti-automorphism $\tau$ of $\EuScript{A}$.  This approach can be extended to all conical theories:

\begin{Lemma}[Klyuev, forthcoming]\label{lem:sphere-positive}
    For a conical theory $(G,\bfN)$, the sphere trace $T_{\mathrm{sph}}$ is positive, with respect to an antilinear automorphism $\rho$ of $\EuScript{A}$ that preserves the filtration $F_{\bullet}\EuScript{A}$.
\end{Lemma}

\begin{Theorem}\label{thm:ugly-splitting}
    Suppose that $(G,\bfN)$ is ugly, and let $V\subset\C[\M(G,\bfN)]$ be the space of functions of degree $1$, so that the Poisson bracket restricts to an alternating form $\omega\colon V\times V\to\C$.
    \begin{enumerate}
        \item The form $\omega$ is non-degenerate.
        \item We have $\M(G,\bfN)\cong V^*\times\M'$ as graded Poisson varieties, where $V^*$ carries the constant symplectic structure given by $\omega$, and $\M'$ is an affine Poisson variety with a contracting $\Gm$-action and no non-constant functions of degree $1$.
        The symplectic leaves of $\M(G,\bfN)$ are the products $V^*\times L'$ for $L'$ a symplectic leaf of $\M'$.
        In particular, $\M(G,\bfN)$ has no zero-dimensional leaves, and $V^*\times\{o'\}$, where $o'$ is the cone point of $\M'$, is its unique leaf of minimal dimension.
    \end{enumerate}
\end{Theorem}

\begin{proof}
    Since $\rho$ commutes with $\rho^2=g$, it preserves $\EuScript{A}^{\mathrm{odd}}$; as it also preserves $F_1\EuScript{A}$, it induces an antilinear map of $V=\EuScript{A}_1=F_1\EuScript{A}\cap\EuScript{A}^{\mathrm{odd}}$ to itself.
    For any $x,y\in V$, we have   \[T_{\mathrm{sph}}(xy)=T_{\mathrm{sph}}(y\,g(x))=-T_{\mathrm{sph}}(yx).\]  Therefore, for $x\neq 0$, the positivity of $T_{\mathrm{sph}}$ (\cref{lem:sphere-positive}) gives
    \[0<T_{\mathrm{sph}}(x\,\rho(x))=\tfrac{1}{2}T_{\mathrm{sph}}(x\rho(x)-\rho(x)x)=\tfrac{1}{2}\,\omega(x,\rho(x))\,T_{\mathrm{sph}}(1),\]
    so $\omega(x,\rho(x))\neq 0$, and $x$ is not in the kernel of $\omega$.

    For (2), choose a basis $x_1,\dots,x_k,y_1,\dots,y_k$ of $V$ with $\omega(x_i,y_j)=\delta_{ij}$ and $\omega(x_i,x_j)=\omega(y_i,y_j)=0$, and let $P=\C[\M(G,\bfN)]$.
    For $f\in V$, the derivation $\{f,-\}$ of $P$ lowers degrees by $1$, so it is locally nilpotent, and any two such derivations commute, since $[\{f,-\},\{f',-\}]=\{\{f,f'\},-\}$ and $\{f,f'\}$ is a constant.
    This gives a Poisson version of the standard result splitting a Weyl algebra off a non-commutative algebra.
    By \cite[Th.~2.3]{bavulaGeneratorsDefining2007}, if $\delta_1,\dots,\delta_m$ are commuting locally nilpotent derivations of a commutative $\C$-algebra $S$, and $s_1,\dots,s_m\in S$ satisfy $\delta_i(s_j)=\delta_{ij}$, then $S=S^{\delta}[s_1,\dots,s_m]$, with $s_1,\dots,s_m$ algebraically independent over the common kernel $S^{\delta}$ of the $\delta_i$.
    We apply this to the $2k$ derivations $\{-,y_i\}$ and $\{x_i,-\}$ of $P$, which take the value $1$ on $x_i$ and $y_i$ respectively and vanish on the other basis vectors.
    Their common kernel is the Poisson centralizer $P'=\{r\in P:\{V,r\}=0\}$ of $V$, so $P=P'[x_1,y_1,\dots,x_k,y_k]$, with $x_1,\dots,y_k$ algebraically independent over $P'$.
    The subalgebra $P'$ is graded, closed under the Poisson bracket by the Jacobi identity, and Poisson commutes with $V$, so multiplication gives an isomorphism of graded Poisson algebras $P'\otimes\C[V^*]\cong P$, that is, $\M(G,\bfN)\cong V^*\times\M'$ with $\M'=\Spec P'$.

    The symplectic leaves of a product with a symplectic factor are the products of that factor with the leaves of the other factor, so the leaves of $\M(G,\bfN)$ are the products $V^*\times L'$; in particular, $\M'$ has finitely many leaves.
    Since $P'_1=0$, the argument after \cref{def:good} shows that the cone point $o'$ is the unique zero-dimensional leaf of $\M'$, so $V^*\times\{o'\}$ is the unique leaf of $\M(G,\bfN)$ of minimal dimension $\dim V$.
\end{proof}
For bad theories, however, both behaviors occur: some have zero-dimensional leaves, and some do not.  For instance, $(\Gm,0)$ is bad, and its Coulomb branch $T^*\Gm$ is a single leaf.  On the other hand, the example below shows that a bad Coulomb branch can have arbitrarily many zero-dimensional leaves.
\begin{Example}\label{ex:bad}
Assume that $\bfN=\mathfrak{g}$.
In this case, the classical description of the Coulomb branch is correct and we have an isomorphism $\M(G,\fg)\cong T^*\Tvee/W$ \cite[Prop. 6.14]{BFN}.
For $G$ of positive rank, this is a bad but weakly conical theory, since the monopole operator of each non-trivial coweight has degree $0$.

In particular, if $G$ is semi-simple, then for each fixed point $t$ of $W$ in $\Tvee$, the image of $(0,t)$ is a zero-dimensional leaf: its stabilizer $W$ acts on the tangent space $\LT\oplus\LT^*$ without non-zero fixed vectors, since $\LT^W=0$.
Taking $G=PGL(n)$, whose dual torus is the diagonal torus of $SL(n)$, the symplectic leaves are the images of the connected components of the loci of points of $\LT\times\Tvee$ with a given stabilizer in $W=S_n$.
This stabilizer is a Young subgroup of $S_n$, and its fixed locus is zero-dimensional precisely when the stabilizer is all of $S_n$.  There are exactly $n$ such fixed points, the points $(0,\zeta I)$ with $\zeta^n=1$.
\end{Example}
More complicated examples of bad theories with multiple zero-dimensional leaves are given in \cite{bourgetTaleCones2023}.

\begin{Example}\label{ex:SL2-flavours}
Bad theories with zero-dimensional leaves also occur with simply connected gauge group.
Let $G=SL(2)$ and $\bfN=(\C^2)^{\oplus 2}$; the monopole operator of the coroot $\alpha^{\vee}$ has degree $0$, so the theory is bad.
With $x=e^{\alpha^{\vee}}$ and $w$ the coordinate on $\LT$ with $\langle w,\alpha^{\vee}\rangle=1$, the Coulomb branch is the surface $u^2=z(v^2-4)$ in the coordinates $z=w^2$, $v=x+x^{-1}$, $u=w(x-x^{-1})$ (cf.\ \cite[Lem.~6.9(1)]{BFN}), the $D_2$ ALF space of \cite[\S 2.4]{seibergGaugeDynamics1997}.
Its only singularities are two $A_1$ singularities, at $w=0$, $x=\pm1$, so this bad theory has exactly two zero-dimensional leaves; they are exchanged by $x\mapsto -x$.
This example is discussed in \cite[\S 5(iv)]{nakajimaQuestionsProvisional2015}, where the Higgs branch is shown to be the union of two surfaces meeting at the origin \cite[Prop.~5.15]{nakajimaQuestionsProvisional2015}, so intriguingly, we still have an order-reversing bijection of the leaves of the two branches.
These leaves are seen by larger theories: for $G=Sp(2n)$ and $\bfN=(\C^{2n})^{\oplus 2}$, the flat given by the center of the Levi subgroup $Sp(2)\times\Gm^{n-1}$ has residual theory $(SL(2),(\C^2)^{\oplus 2})$, with $Z$ trivial and $\bar{\Gamma}_{\lambda}$ acting trivially on its Coulomb branch, so \cref{thm:leaf-bijection} gives two leaves of $\M(G,\bfN)$ with this flat.
\end{Example}
\subsection{Comparison with the Higgs branch}\label{subsec:Higgs-comparison}
In this subsection, we assume that we are symmetrizer-free.

Recall that the Higgs branch $\M_{\Higgs}(G,\bfN)=\mu^{-1}(0)/\!\!/G$ is a symplectic GIT quotient, where $\mu\colon T^*\bfN\to \LG^*$ is the moment map.
Nakajima asks whether Coulomb and Higgs leaves correspond with closure order reversed \cite[Question 2.1(3)]{nakajimaQuestionsProvisional2015}. Examples in affine type A and for the Jordan quiver show that this can fail for the full sets of leaves.
\notation{$\M_{\Higgs}(G,\bfN)$}{The Higgs branch of the representation $\bfN$ of $G$}

Our main result \cref{thm:leaf-bijection} suggests a first approximation to such a correspondence: it associates to each leaf of $\M(G,\bfN)$ a flat, together with the extra data coming from the action of $Z^{\vee}\rtimes \bar{\Gamma}_{\lambda}$ on the zero-dimensional leaves of $\M(\Gl^1,\Nl)$.
On the other hand, each leaf of $\M_{\Higgs}(G,\bfN)$ is a connected component of a stratum on which the conjugacy class of the stabilizer of a closed-orbit representative is fixed.

Given a point $[x]\in \M_{\Higgs}(G,\bfN)$, choose a representative $x\in \mu^{-1}(0)$ with closed $G$-orbit, and let $G_x$ be its stabilizer, which is reductive by Matsushima's theorem since the orbit is closed.
We can assume that we have chosen a maximal torus $T$ of $G$ such that the identity component $T_x$ of $G_x\cap T$ is a maximal torus of $G_x$.
In this case, $T_x$ is the identity component of the common kernel of the weights on which $x$ has non-trivial component, so its Lie algebra, which we denote $\LT_x$, is a flat.\notation{$T_x,\LT_x$}{Identity component of $G_x\cap T$ and its Lie algebra}
For example, when $G=T$ is a torus, this recovers the usual hypertoric picture: $\LT_x$ is cut out by the weights that appear in $x$.
\notation{$G_x$}{Stabilizer in $G$ of a point $x\in T^*\bfN$}

Let $\Leaf{\M(G,\bfN)}$ be the set of leaves of $\M(G,\bfN)$, and $\Leaf{\M_{\Higgs}(G,\bfN)}$ the set of leaves of $\M_{\Higgs}(G,\bfN)$.
\notation{\vtop{\hbox{$\Leaf{\M(G,\bfN)}$,}\hbox{$\Leaf{\M_{\Higgs}(G,\bfN)}$}}}{Sets of symplectic leaves on the Coulomb and Higgs branches}

\begin{Definition}
    Define $\CH\subset \Leaf{\M(G,\bfN)}\times \Leaf{\M_{\Higgs}(G,\bfN)}$ by declaring that $(L,L')\in \CH$ if, for a generic point $[x]\in L'$, the set $U_L$ is the image of $\LT_x$ in $\LT/W$.
    This is independent of the choices of point and tori, since the stabilizer of a generic point is constant along a leaf up to conjugacy, $T_x$ is unique up to conjugation by $G_x$, and $T$ is unique up to conjugation by $C_G(T_x)$.
\end{Definition}
\notation{$\CH$}{Relation between Coulomb and Higgs leaves defined by matching flat images}This correspondence need not be the graph of a bijection.
There are several issues that can arise:
\begin{enumerate}
    \item There may be distinct leaves $L,L'$ of $\M(G,\bfN)$ with $U_L=U_{L'}$, so all of these leaves will be related to the same leaves of $\M_{\Higgs}(G,\bfN)$.
    \item A given flat may fail to occur as $\LT_x$ for any leaf of $\M_{\Higgs}(G,\bfN)$, so a leaf of $\M(G,\bfN)$ may not be related to any leaf of $\M_{\Higgs}(G,\bfN)$.
    \item There may be multiple leaves of $\M_{\Higgs}(G,\bfN)$ whose corresponding stabilizer has the same maximal torus, so all of these leaves will be related to the same leaves of $\M(G,\bfN)$.
\end{enumerate}
Issue (1) is already visible in \cref{ex:bad}: for $G=PGL(n)$ the $n$ zero-dimensional leaves all have $U_L=\{0\}$.
None of them is related to a leaf of $\M_{\Higgs}(G,\bfN)$, so this is also an instance of Issue (2): identifying $T^*\mathfrak{pgl}_n$ with $\mathfrak{sl}_n\times\mathfrak{sl}_n$, a point of $\mu^{-1}(0)$ with closed $G$-orbit is a pair of commuting semi-simple matrices, so it is conjugate into $\LT\oplus\LT^*$ and has $\LT_x=\LT$.
Issues (2) and (3) occur for $G=GL(n)$, $\bfN=(\C^n)^{\oplus \ell}\oplus \mathfrak{gl}_n$ with $\ell\geq 1$, discussed in more detail in \cref{ex:Hilbert,ex:Hilbert-ellgt1}. 
These examples suggest that the correct comparison should single out a distinguished subset of the leaves, called ``special,'' rather than all leaves at once.
A definition of special leaves is given in \cite[\S 6.3]{BLPWgco} as the supports of primitive ideals of an appropriately integral quantization, but this discussion suggests a possible alternate definition.
\begin{Question}\label{conj:special}
    What is the relationship between the special leaves of $\M(G,\bfN)$ and the good leaves, that is, the leaves $L$ for which $U_L$ is good in the sense of \cref{def:good}?
    Does the relation $\CH$ give a bijection between the special leaves of $\M(G,\bfN)$ and the special leaves of $\M_{\Higgs}(G,\bfN)$?
\end{Question}
\begin{Example}\label{ex:abelian}
    If $G$ is a torus with unimodular action (every subset of the weights of $\bfN$ generates a saturated sublattice), then the theory $(\Gl^1,\Nl)$ is good if and only if the corresponding flat is coloop-free (each weight vanishing on it lies in the span of the other weights vanishing on it), and ugly otherwise.
    Indeed, the monopole operator of a non-zero cocharacter $\gamma$ of $\Gl^1$ has degree $\sum_w|\langle w,\gamma\rangle|$ ranging over the weights $w$ of $\Nl$, which is positive since $\Gl^1$ acts almost faithfully on $\Nl$. It equals $1$ exactly when $\langle w,\gamma\rangle=\pm 1$ for one weight $w$ and $\langle w',\gamma\rangle=0$ for all the others, which forces $w$ to be a coloop; conversely, by unimodularity, every coloop $w$ admits such a $\gamma$. In this case, the residual theory is ugly, so there is no leaf corresponding to this flat.
    Thus there is a unique leaf of $\M(G,\bfN)$ for each coloop-free flat, which is good, and none for any other flat.

    The leaves of $\M_{\Higgs}(G,\bfN)$ are classified by the coloop-free flats of the Gale dual arrangement \cite[\S 2]{proudfootIntersectionCohomology2007}; these correspond to the coloop-free flats above by taking the complement of the sets of weights vanishing on the flat.
Thus $\CH$ is the bijection of \cite[Th. 10.8]{BLPWgco}, given by taking complements. Every leaf on either side is special \cite[\S 9.3(vii)]{BLPWgco}, and every Coulomb leaf is good.
\end{Example}
\begin{Example}\label{ex:adjoint}
    If $G=GL(n)$ and $\bfN=\mathfrak{gl}_n$, then $\M(G,\bfN)$ is the $n$th symmetric power of $\C\times \Gm$, with integrable system $\Sym^n(\C\times\Gm)\to\Sym^n\C$ given by the first projection.
The flats in $\C^n$ are the loci obtained by choosing a set partition of the $n$ coordinates  and requiring that the coordinates in each part be equal.  
    The image in $\C^n/S_n$ only depends on the sizes of the sets, giving a usual partition $\underline{n}=(n_1,\dots,n_k)$ of $n$.
    In this case, the Levi subgroup $\Gl$ corresponds to the partition $\underline{n}$, and $\Nl$ is the sum of the adjoint representation of each factor.
    In particular, the identity component $\Gl^0$ of the kernel of the action of $\Gl$ on $\Nl$ is the center of this Levi, which is a torus of rank equal to the number of parts of $\underline{n}$, and $\Gl^1=\prod PGL(n_i)$, where $n_i$ are the parts of $\underline{n}$.  
    
    Thus, the Coulomb branch $\M(\Gl^1,\Nl)$ is a product \[\prod \M(PGL(n_i),\mathfrak{pgl}_{n_i})=\prod T^*(\Gm^{n_i})_0/S_{n_i}\] where $(\Gm^{n_i})_0$ denotes the determinant-1 diagonal $n_i\times n_i$ matrices.
    By \cref{ex:bad}, the zero-dimensional leaves of this Coulomb branch are the $\prod_i n_i$ points obtained by choosing a scalar matrix $\zeta I$ with $\zeta^{n_i}=1$ in each factor.
    Here $Z=\prod_i\mu_{n_i}$, the kernel of $\Gl\to\prod_i(PGL(n_i)\times\Gm)$, $g\mapsto([g_i],\det g_i)_i$.
    Its dual $Z^{\vee}$ acts through the centers of the dual groups $SL(n_i)$, by multiplication by the same block scalar matrices, so it acts simply transitively on these zero-dimensional leaves, and there is a unique leaf of $\M(G,\bfN)$ corresponding to the flat associated to $\underline{n}$.  In contrast to the abelian case, only the dense leaf is good. 
\end{Example}
\begin{Example}\label{ex:Hilbert}
    If $G=GL(n)$ and $\bfN=\C^n\oplus \mathfrak{gl}_n$, then the Coulomb branch $\M(G,\bfN)$ and Higgs branch $\M_{\Higgs}(G,\bfN)$ are the $n$th symmetric power of $\mathbb{A}^2$, equipped with the integrable system given by the product of the two coordinates in each factor of $\mathbb{A}^2$.

    The flats include all the ones discussed in \cref{ex:adjoint}, but now there are also weight hyperplanes corresponding to one coordinate being zero.
    Equivalently, to specify a flat up to the action of $W=S_n$ one chooses an integer $0\leq n_0\leq n$, recording how many coordinates are forced to be zero, together with a partition $\underline{n}$ of $n-n_0$, recording how the remaining non-zero coordinates are grouped into equal blocks.
    We then have $\Gl=GL(n_0)\times GL(n_1)\times \cdots \times GL(n_k)$ where $\underline{n}=(n_1, \dots, n_k)$, and $\Gl^1=GL(n_0)\times PGL(n_1)\times \cdots \times PGL(n_k)$, acting on $\Nl=\C^{n_0}\oplus\mathfrak{gl}_{n_0}\oplus\bigoplus_{i=1}^k\mathfrak{gl}_{n_i}$.

    If $n_0>0$, then $(GL(n_0), \C^{n_0}\oplus \mathfrak{gl}_{n_0})$ is ugly: the contributions of $\mathfrak{gl}_{n_0}$ and of the roots to the degree of a monopole operator cancel, so a non-zero coweight $\gamma$ has degree $\sum_i|\gamma_i|$, which is $1$ for $\gamma=(1,0,\dots,0)$.
    Correspondingly, $\Sym^{n_0}\mathbb{A}^2$ has a positive-dimensional minimal stratum isomorphic to $\mathbb{A}^2$.
    Hence, this theory has no zero-dimensional leaves, so we only get Coulomb leaves in the case $n_0=0$, where we recover exactly the same description of the leaves as in \cref{ex:adjoint}.

On the Higgs side the leaves are also indexed by partitions of $n$. Their stabilizers are Levi subgroups, all of full rank, so every Higgs leaf is related to the open Coulomb leaf and no other.

    This meshes with the well-known fact that the closure order on the leaves of the symmetric power of $\mathbb{A}^2$ is given by the refinement order on partitions \cite[\S 3.3 and App.~B]{bourgetHasseDiagram2022}, so for $n\geq 4$ there is no order-reversing bijection between the leaves of $\M(G,\bfN)$ and $\M_{\Higgs}(G,\bfN)$.  As in the previous example, only the dense leaf is good.
\end{Example}

\begin{Example}\label{ex:Hilbert-ellgt1}
    We can generalize further by considering $G=GL(n)$ and $\bfN=(\C^n)^{\oplus \ell} \oplus \mathfrak{gl}_n$ for $\ell>1$.
    In this case: 
    \begin{itemize}
        \item The Coulomb branch $\M(G,\bfN)$ is the $n$th symmetric power of $\mathbb{A}^2/\Z_{\ell}$, with the integrable system given by taking the product of the two coordinates in $\mathbb{A}^2$.
\item The Higgs branch $\M_{\Higgs}(G,\bfN)$ is the affine quiver variety $\mathcal{M}_0(n,\ell)$ of the Jordan quiver, that is, the Uhlenbeck partial compactification of the moduli of framed rank-$\ell$ instantons on $\mathbb{A}^2$ of charge $n$, which is the affinization of the moduli of rank-$\ell$ torsion-free sheaves on $\mathbb{P}^2$ framed at $\infty$ with $c_2=n$. 
    \end{itemize}
    
    Since $\ell>1$, we have that $(GL(n_0), (\C^{n_0})^{\oplus \ell}\oplus \mathfrak{gl}_{n_0})$ is good for all $n_0$: the monopole operator of a non-zero coweight $\gamma$ has degree $\ell\sum_i|\gamma_i|\geq\ell\geq 2$.
    So, compared with \cref{ex:Hilbert}, the combinatorics of the flats is the same, but the residual theory at the origin is now good rather than ugly.
    Combined with the analysis of the $PGL(n_i)$ factors in \cref{ex:adjoint}, this shows that there is a unique leaf of $\M(G,\bfN)$ corresponding to each flat, that is, to each choice of $n_0$ and $\underline{n}$.
    In terms of the symmetric power of $\mathbb{A}^2/\Z_{\ell}$, the leaf corresponding to $n_0$ and $\underline{n}$ is the locus where exactly $n_0$ of the points are at the origin of $\mathbb{A}^2/\Z_{\ell}$ and the remaining points coincide in groups of sizes given by $\underline{n}$.

On the Higgs side, a generic point of a leaf of $\M_{\Higgs}(G,\bfN)$ is represented by a decomposition $\C^n=V_0\oplus V'$, where the $n_0$-dimensional summand $V_0$ carries a simple representation of the framed quiver, that is, a genuine instanton of rank $\ell$ and charge $n_0$, and $V'$ is the sum of the one-dimensional representations given by $j$ distinct points of $\mathbb{A}^2$, with multiplicities $m_1,\dots,m_j$.
The stabilizer is $GL(m_1)\times\cdots\times GL(m_j)$, acting trivially on $V_0$ (it must fix the framing, so there is no scalar factor on $V_0$).
Its maximal torus has rank $n-n_0$, and its Lie algebra is the flat on which the $n_0$ coordinates corresponding to $V_0$ vanish.
Thus the Coulomb leaves related to Higgs leaves are exactly the good leaves, with $0\leq n_0\leq n$ and $\underline n=(1,\dots,1)$.
\end{Example}

We can refine this correspondence by asking how the geometry of slices and leaves compares on the two sides.
Fix a flat $U_\lambda$ with generic point $\lambda$, and suppose that its image $U$ in $\LT/W$ corresponds to at least one leaf in $\M_{\Higgs}(G,\bfN)$.
Choose a leaf $L$ maximal among these with respect to the closure order, and let $x$ be a point of $\mu^{-1}(0)\cap T^*\Nl$ with closed $G$-orbit representing $L$.
Let $T_x$ be the subtorus of $T$ with Lie algebra $U_\lambda$.
Its fixed locus in $T^*\bfN$ is $T^*\Nl$, so it lies in $G_x$.
Since $L$ corresponds to $U$, the maximal tori of $G_x$ have dimension $\dim U_\lambda$, so $T_x$ is a maximal torus of $G_x$.

The space $T^*\Nl$ carries a natural action of $N_G(T_x)$, but this action is not faithful, since $T_x$ acts trivially.
Let $K$ be its kernel, so $K$ is a normal subgroup of $N_G(T_x)$ containing $T_x$.
Furthermore, the Lie algebra of $N_G(T_x)$ is precisely $\LG^{T_x}$, and the restriction of the moment map for the action of $G$ on $T^*\bfN$ to $T^*\Nl$ naturally lands in $(\LG^*)^{T_x}$.
This gives the moment map for the action of $N_G(T_x)$ on $T^*\Nl$.
Its component along the Lie algebra of $K$ vanishes, since $K$ acts trivially, so it descends to a moment map for $N_G(T_x)/K$, whose zero fiber is $\mu^{-1}(0)\cap T^*\Nl$.

We can thus consider the Higgs branch $\M_{\Higgs}(N_G(T_x)/K,\Nl)$, which is naturally equipped with a Poisson map $\M_{\Higgs}(N_G(T_x)/K,\Nl)\to \M_{\Higgs}(G,\bfN)$. 
\begin{Lemma}\label{lem:Higgs-leaf-normalizer}
        The leaf $L$ in $\M_{\Higgs}(G,\bfN)$ is isomorphic to an open subset of the Higgs branch $\M_{\Higgs}(N_G(T_x)/K,\Nl)$.
\end{Lemma}
\begin{proof}
 We can also write $\Nl=\bfN^{T_x}$.
 Since $T_x\subset G_x$, every point of $L$ has a representative in $T^*\Nl$; indeed, $T^*\Nl\supset T^*\bfN^{G_x}$.
 Let $V$ be the set of points of $\mu^{-1}(0)\cap T^*\Nl$ with closed $G$-orbit lying over $L$.
 The stabilizer type of closed orbits is constant along $L$, so for $y\in V$ the group $G_y$ is conjugate to $G_x$; since it contains $T_x$, the torus $T_x$ is a maximal torus of $G_y$.

If two points $y,y'\in V$ are conjugate by an element $g\in G$, then $gT_xg^{-1}$ and $T_x$ are maximal tori of $G_{y'}$, so there is an element $h\in G_{y'}$ such that $hgT_xg^{-1}h^{-1}=T_x$.
Thus $hg\in N_G(T_x)$ and $hg\cdot y=y'$.
Conversely, if $y$ and $y'$ lie in the same orbit of $N_G(T_x)$, then they certainly lie in the same orbit of $G$.
By \cite[\S 3, Cor. 1]{lunaAdhrencesDorbite1975}, a point of $T^*\Nl$ has closed $G$-orbit if and only if it has closed $N_G(T_x)$-orbit, and by the main result of \cite{lunaAdhrencesDorbite1975}, the induced map of quotients is finite.
Since $K$ acts trivially on $T^*\Nl$, the orbits of $N_G(T_x)$ and $N_G(T_x)/K$ on $T^*\Nl$ are the same.
Hence the map $\M_{\Higgs}(N_G(T_x)/K,\Nl)\to\M_{\Higgs}(G,\bfN)$ restricts to a finite bijective morphism from the preimage of $L$ onto $L$, which is an isomorphism by Zariski's main theorem, since $L$ is smooth.

This preimage is open: by semicontinuity of stabilizers, closed-orbit points of $\mu^{-1}(0)\cap T^*\Nl$ near $V$ have stabilizers conjugate to subgroups of $G_x$ containing $T_x$, so with maximal torus $T_x$; they therefore lie over leaves corresponding to $U$ whose closure contains $L$, and these equal $L$ by maximality.
\end{proof}

Since $\lambda$ is generic in $U_\lambda=\operatorname{Lie}T_x$, we have $\Gl=C_G(T_x)=N_G(T_x)^\circ$ and $(K\cap\Gl)^\circ=\Gl^0$. Thus $\Gl^1\to(N_G(T_x)/K)^\circ$ is an isogeny whose kernel acts trivially on $\Nl$. Thus the quotient of $\M_{\Higgs}(\Gl^1,\Nl)$ by the component group of $N_G(T_x)/K$ is $\M_{\Higgs}(N_G(T_x)/K,\Nl)$.
\begin{Corollary}\label{cor:Higgs-leaf-cover}
    Each leaf $L$ of $\M_{\Higgs}(G,\bfN)$ which is maximal among those corresponding to the image $U$ of a flat $U_\lambda$ has a finite cover by an open subset of $\M_{\Higgs}(\Gl^1,\Nl)$.
\end{Corollary}

This is an approximate answer to the slice portion of \cite[Question 2.6]{nakajimaQuestionsProvisional2015}.
Up to taking connected components and dealing with bad cases, the slice to a leaf of $\M(G,\bfN)$ is the Coulomb branch of a theory whose Higgs branch is approximately the corresponding dual leaf.   

We also expect a dual version of this statement, describing a leaf of the Coulomb branch in terms of the Coulomb branch of the theory whose Higgs branch gives the slice to the corresponding Higgs leaf.
On the Higgs side, this process is well-understood:
the infinitesimal action on $x$ gives a $G_x$-equivariant map $\mathsf{a}\colon\LG/\LG_x\to T^*\bfN$ from the quotient of the adjoint representation, and by \cite[(2.5)]{nakajimaQuestionsProvisional2015}, the slice to the leaf at $x$ is the reduction by $G_x$ of a $G_x$-invariant complement to the fixed subspace in the symplectic vector space $(\operatorname{im}\mathsf{a})^{\perp}/\operatorname{im}\mathsf{a}$, where $\perp$ denotes the symplectic orthogonal.
This suggests there is an analogous description of the leaf in the Coulomb branch in terms of the same theory: this is the strata part of \cite[Question 2.6]{nakajimaQuestionsProvisional2015}, which proposes the Coulomb branch of $G_x$ acting on this complement.

To make this precise, let $x$ now be any point of $\mu^{-1}(0)$ with closed $G$-orbit such that $T_x$ is a maximal torus of $G_x$ with Lie algebra $U_\lambda$;  let $L_x$ be the leaf of $\M_{\Higgs}(G,\bfN)$ containing the orbit of $x$.
Suppose that the complement above is isomorphic to $T^*N_x$ for a representation $N_x$ of $G_x$.
Suppose also that $U$ is good, so that \cref{thm:leaf-bijection} gives a unique leaf $L$ of $\M(G,\bfN)$ with $U_L=U$.
Since $\mu(x)=0$, the image of $\mathsf{a}$ is isotropic, so $S_x=(\operatorname{im}\mathsf{a})^{\perp}/\operatorname{im}\mathsf{a}$ is a symplectic representation of $G_x$, and its fixed subspace $S_x^{G_x}$ is the tangent space to $L_x$ at $x$.
Since $G_x$ is reductive, $S_x\cong T^*N_x\oplus S_x^{G_x}$, and there is an isomorphism of representations of $G_x$
\[T^*\bfN\cong \LG/\LG_x\oplus(\LG/\LG_x)^*\oplus T^*N_x\oplus S_x^{G_x}.\]

\cite[Question 2.6]{nakajimaQuestionsProvisional2015} suggests a connection between the symplectic leaf $L$ and the Coulomb branch $\M(G_x,N_x)$.  We have to be careful about what this means, since the group $G_x$ may be disconnected;  in this case, we interpret $\M(G_x,N_x)$ as the quotient $\M(G_x^{\circ},N_x)/\pi_0(G_x)$.

For a coweight $\nu$ of $T_x$, summing $|\chi(\nu)|$ over the weights $\chi$ of both sides shows that, in the degree formula of \cref{rem:semisimple-never-ugly}, the weights of $\bfN$ lost in passing to $N_x$ exactly cancel the roots of $G$ that are not roots of $G_x$, so the monopole operators of $(G,\bfN)$ and of $(G_x,N_x)$ attached to $\nu$ have the same degree.
This suggests that there is a finite surjective Poisson morphism $\M(G_x,N_x)\to\overline{L}$, though examples show that asking this morphism to be birational is too optimistic.

Both sides carry residual integrable systems, and the bases of these systems differ by a finite group:
since the Weyl group $W_x=N_{G_x}(T_x)/C_{G_x}(T_x)$ of $G_x$ is a subgroup of $N_G(T_x)/C_G(T_x)\cong\bar{\Gamma}_{\lambda}$, the expected morphism should cover the quotient map $U_\lambda/W_x\to U_\lambda/\bar{\Gamma}_{\lambda}$, of degree $|\bar{\Gamma}_{\lambda}|/|W_x|$, with generic fibres on both sides given by copies of $T_x^{\vee}$.
For $\M(G_x,N_x)$, this follows from \cref{lem:slice-ours} at a generic point of $\operatorname{Lie}(T_x)$; the vectors of $N_x$ fixed by $T_x$ form a trivial representation, which does not change the Coulomb branch of a torus.
For $L$, recall that $\Gl^0=T_x$, since $\Gl^0$ fixes $x$ and centralizes $T_x$; by the proof of \cref{thm:leaf-bijection}, the preimage of $L$ in $\M(\bGl,\Nl)$ is $\{p\}\times\M(\bGl^0,0)$, where $p$ is the cone point, and its fibres over $U_\lambda$ are copies of $(\bGl^0)^{\vee}$, whose quotient by $Z^{\vee}$ is $(\Gl^0)^{\vee}=T_x^{\vee}$.
So the morphism should have degree $|\bar{\Gamma}_{\lambda}|/|W_x|$ too.
For example, if $G=GL(2)$ and $\bfN=\Sym^2\C^2\oplus\det$, then the flat $U_\lambda=\C(1,-1)$ is good and every such point $x$ has $G_x=T_x$ and $N_x=0$, so $W_x=1$, while $\bar{\Gamma}_{\lambda}=W$.
Here $\overline{L}$ is the reduction $\M(SL(2),\bfN)=\M(SL(2),\mathfrak{sl}_2)=(\Aone\times\Gm)/\{\pm 1\}$ of \cite[Prop.~3.18]{BFN}, and the morphism from $\M(T_x,0)=\Aone\times\Gm$ is the quotient map, of degree $2$, covering the quotient $\Aone\to\Aone/\{\pm 1\}$ of the bases.
\section{Quiver varieties}\label{sec:quiver-varieties}

The classification of leaves in \cref{subsec:generic-fibers} is particularly clean for quiver gauge theories.
Let $I$ be the set of vertices of the quiver, and let $i\to j$ range over its arrows.
For convenience, let \[\GL_{\Bv}=\prod_{i\in I}\GL_{v_i}\qquad \PGL_{\Bv}=\GL_{\Bv}/\Gm\qquad \bfN_{\Bv}=\bigoplus_{i\to j}\Hom(\C^{v_i},\C^{v_j})\qquad V=\bigoplus_{i\in I}\C^{v_i}.\]
\notation{$\GL_{\Bv},\PGL_{\Bv},\bfN_{\Bv}$}{Quiver gauge group, its quotient by the diagonal scalars, and the arrow representation for dimension vector $\Bv$}

 In this case, a cocharacter of $\PGL_{\Bv}$ corresponds to a grading on $V$, up to an overall grading shift coming from the quotient by $\Gm$ in the definition of $\PGL_{\Bv}$.
 This gives a decomposition of the dimension vector as a sum $\Bv=\Bv^{(1)}+\cdots +\Bv^{(m)}$.
 If this cocharacter is generic in its flat (so that each $\Bv^{(i)}$ has connected support and is not $k e_j$ with $k\geq 2$ at a vertex $j$ without loops), the corresponding residual theory can be written as
 \[\Nl=\bigoplus_{i}\bfN_{\Bv^{(i)}} \qquad \qquad\Gl^1=\prod \PGL_{\Bv^{(i)}}\]
so the smaller Coulomb branch that describes the slice (\cref{cor:slice-to-leaf}) is given by \[\M(\Gl^1,\Nl)\cong \prod \M(\PGL_{\Bv^{(i)}},\bfN_{\Bv^{(i)}}). \]

Thus, by \cref{thm:leaf-bijection}, to understand the leaves of Coulomb branches of quiver gauge theories, it suffices to understand zero-dimensional leaves in the residual theories.  

Recall that our quiver determines a symmetric generalized Cartan matrix $C$: its diagonal entry $c_{ii}$ is $2$ minus twice the number of edge-loops at $i$, and for $i\neq j$, $-c_{ij}$ is the number of edges joining $i$ and $j$.
We can define a bilinear form on the space of dimension vectors $\Z^{I}$ by $\langle \Bv,\Bv'\rangle=\Bv^{\top} C \Bv'$.\notation{$C,\langle \Bv,\Bv'\rangle$}{Cartan matrix of the quiver, and its bilinear form on $\Z^I$}
This form controls the goodness and conicity of the residual theories as follows:
\begin{Lemma}[\mbox{cf. \cite[(5.3)]{nakajimaQuestionsProvisional2015}, \cite[Lem. A.5]{muthiahFundamentalMonopole2024}}]
    The degree of the monopole operator for the fundamental coweight $\omega_{\mathbf{m}}$ (the cocharacter whose components at vertex $i$ are $1$ with multiplicity $m_i$ and $0$ with multiplicity $v_i-m_i$) is  $\deg \omega_{\mathbf{m}}=-\langle \Bm,\Bv-\Bm\rangle$.
    Thus, the theory $(\PGL_{\Bv},\bfN_{\Bv})$ is good if and only if $\langle \Bm,\Bv-\Bm\rangle\leq -2$ for all $\Bm$ strictly between $0$ and $\Bv$.
\end{Lemma}
Muthiah--Weekes state this for framed quivers without edge-loops.
Nakajima's computation \cite[(5.3)]{nakajimaQuestionsProvisional2015} is written for ADE quivers, but it holds verbatim for any quiver, with $C$ as above.
For a cocharacter $\gamma$ with weights $\gamma^{(1)}>\cdots>\gamma^{(r)}$ on pieces of dimension $\beta^{(1)},\dots,\beta^{(r)}$, it gives
\begin{align*}
\deg\gamma&=-\sum_{k<l}(\gamma^{(k)}-\gamma^{(l)})\langle\beta^{(k)},\beta^{(l)}\rangle\\
&=\sum_{s=1}^{r-1}(\gamma^{(s)}-\gamma^{(s+1)})\deg\omega_{\beta^{(1)}+\cdots+\beta^{(s)}},
\end{align*}
which gives the goodness criterion.

Recall that if $C$ is symmetric, so that the quiver carries no additional symmetrizer data, there is a set of dimension vectors $\Sigma_0$, defined in \cite{crawley-boeveyGeometryMoment2001} (see also \cite[\S 2.3]{bellamySymplecticResolutions2021}, where it is denoted $\Sigma_{0,0}$): writing $p(\Bv)=1-\frac{1}{2}\langle \Bv,\Bv\rangle$, it is the set of positive roots $\Bv$ with $p(\Bv)>p(\Bv^{(1)})+\cdots+p(\Bv^{(r)})$ for every decomposition $\Bv=\Bv^{(1)}+\cdots+\Bv^{(r)}$ into $r\geq 2$ positive roots.
These are precisely the dimension vectors of the simple representations of the preprojective algebra by \cite[Th. 1.2]{crawley-boeveyGeometryMoment2001}.
\notation{$\Sigma_0$}{Set of dimension vectors giving simple preprojective representations}\begin{Lemma}\label{lem:quiver-good-Sigma0}
    If $C$ is symmetric, then $(\PGL_{\Bv},\bfN_{\Bv})$ is good if and only if $\Bv \in \Sigma_0$, and $(\PGL_{\Bv},\bfN_{\Bv})$ is conical if and only if the moment map $T^*\bfN_{\Bv}\to \mathfrak{pgl}_{\Bv}^*$ is flat.
\end{Lemma}
\begin{proof}
    By \cite[Cor. 5.7]{crawley-boeveyGeometryMoment2001}, we have that $\Bv \in \Sigma_0$ if and only if $\deg \omega_{\mathbf{m}}=-\langle \Bm,\Bv-\Bm\rangle\geq 2$ for all $0<\Bm<\Bv$.
    This proves that $\Bv \in \Sigma_0$ if and only if the theory is good (compare \cite[\S A.1 and Cor. A.6]{muthiahFundamentalMonopole2024} for the framed analogue).

    Similarly, this shows that the Coulomb branch is conical if and only if $\langle \Bm,\Bv-\Bm\rangle \leq -1$ for all subvectors $0< \Bm< \Bv$.
    Rewriting this using Crawley-Boevey's function $p(\Bv)=1-\frac{1}{2}\langle \Bv,\Bv\rangle$, we find that
     \[\deg \omega_{\mathbf{m}}=p(\Bv)-p(\Bv-\Bm)-p(\Bm)+1. \]

    Thus, conicity holds if and only if $p(\Bv)\geq p(\Bv-\Bm)+p(\Bm)$, and we have seen above that goodness holds if and only if this inequality is always strict.
    If this inequality is violated, then the decomposition $\Bv=\Bm+(\Bv-\Bm)$ shows that the moment map is not flat by \cite[Th. 1.1, (1)$\Leftrightarrow$(4)]{crawley-boeveyGeometryMoment2001}.  

     Suppose the moment map is not flat. Consider a decomposition $\Bv=\Bv^{(1)}+\cdots +\Bv^{(r)}$ into non-zero dimension vectors maximizing $p(\Bv^{(1)})+\cdots + p(\Bv^{(r)})$, subject to minimizing $r$.
     Note that $r>1$, by the failure of flatness and \cite[Th. 1.1(4)]{crawley-boeveyGeometryMoment2001}.
     If $\langle \Bv^{(i)},\Bv^{(j)}\rangle \leq -1$, then we may replace $\Bv^{(i)}$ and $\Bv^{(j)}$ by their sum.
     This weakly increases $p(\Bv^{(1)})+\cdots + p(\Bv^{(r)})$ and strictly decreases $r$.
     Thus, we must have $\langle \Bv^{(i)},\Bv^{(j)}\rangle \geq 0.$ 

     This shows that 
     $\deg \omega_{\mathbf{v}^{(1)}}=-\langle \Bv^{(1)},\Bv^{(2)}+\cdots +\Bv^{(r)}\rangle \leq 0$, so conicity fails.
\end{proof}

Nakajima anticipates the relationship between conicity and flatness of the moment map in \cite[\S 2(iii)--(iv)]{NaCoulomb}, where he compares the conjectural criterion \cite[(2.2)]{NaCoulomb} for good or ugly quiver gauge theories of finite type with \cite[Th. 1.1]{crawley-boeveyGeometryMoment2001}.
Beyond quiver gauge theories, flatness does not imply conicity: the theory of \cref{ex:SL2-flavours} is bad, although its moment map is flat \cite[Prop.~5.15]{nakajimaQuestionsProvisional2015}. We do not know how conicity and flatness are related in general \cite[Question 3.2]{nakajimaQuestionsProvisional2015}.

\begin{Remark}\label{rem:ugly-no-affine}
To illustrate this criterion, we can also use it to identify ugly theories, those whose lowest monopole degree is exactly $1$.
Consider the four-node chain in which the two end nodes each carry an edge-loop and the number of edges connecting successive pairs is $2,1,2$, so that the Cartan matrix and dimension vector are
\[
C=\begin{bmatrix} 0 & -2 & 0 & 0\\ -2 & 2 & -1 & 0\\ 0 & -1 & 2 & -2\\ 0 & 0 & -2 & 0\end{bmatrix},\qquad \Bv=(2,1,1,2).
\]
In this case, the decomposition with $\Bm=(2,1,0,0)$ and $\Bv-\Bm=(0,0,1,2)$ satisfies
\[
\deg\omega_{\Bm}=-\langle \Bm,\Bv-\Bm\rangle = -\Bm^{\top}C(\Bv-\Bm)=1,
\]
so $\Bv\notin\Sigma_0$ by \cref{lem:quiver-good-Sigma0}; since a direct check shows that $\deg\omega_{\Bm'}\geq 1$ for all $0<\Bm'<\Bv$, the theory is ugly.
\end{Remark}

\begin{Corollary}\label{cor:quiver-good-leaves}
    For each unordered tuple $\Bv^{(*)}=(\Bv^{(1)},\ldots,\Bv^{(d)})$ such that $\Bv=\Bv^{(1)}+\cdots +\Bv^{(d)}$ with $\Bv^{(i)}\in \Sigma_0$, let $\LT_{\Bv^{(*)}}\subset\LT$ be the flat of elements whose coordinates are constant on each block of a decomposition of the coordinates matching the tuple $\Bv^{(*)}$ (well defined up to $W$).
    Then we have a unique $(2d-2)$-dimensional leaf $L_{\Bv^{(*)}}$ of $\M(\PGL_{\Bv},\bfN_{\Bv})$ such that $U_{L_{\Bv^{(*)}}}$ is the image of $\LT_{\Bv^{(*)}}$ and whose transverse slice is $\prod_i \M(\PGL_{\Bv^{(i)}},\bfN_{\Bv^{(i)}})$.
    Moreover, $L_{\Bv^{(*)}}\subset \overline{L_{\Bw^{(*)}}}$ if and only if $\Bw^{(*)}$ can be obtained by refining $\Bv^{(*)}$.
\end{Corollary}
\notation{$\LT_{\Bv^{(*)}},L_{\Bv^{(*)}}$}{Flat and leaf of $\M(\PGL_{\Bv},\bfN_{\Bv})$ attached to a decomposition $\Bv=\Bv^{(1)}+\cdots+\Bv^{(d)}$ into elements of $\Sigma_0$}\begin{proof}
Since each $\Bv^{(i)}\in\Sigma_0$ is a positive root, it has connected support and is not of the form $ke_j$ with $k\geq 2$ at a vertex $j$ without loops; hence the residual theory at a generic point of $\LT_{\Bv^{(*)}}$ is $\prod_i(\PGL_{\Bv^{(i)}},\bfN_{\Bv^{(i)}})$.   This theory is good by \cref{lem:quiver-good-Sigma0}, so \cref{thm:leaf-bijection} gives our desired unique leaf and \cref{cor:slice-to-leaf} gives its slice.
The flat $\LT_{\Bv^{(*)}}$ has dimension $d-1$, since $\PGL_{\Bv}$ is the quotient of $\GL_{\Bv}$ by the diagonal scalars, so this leaf has dimension $2d-2$ by \cref{lem:leaf-gives-flat}.
By \cref{lem:closure-relation}, the inclusions between these leaves are induced by the corresponding inclusions of flats, which in turn come from refinement of the decomposition above.  
\end{proof}

We can say more about which residual theories have zero-dimensional leaves using a single Poisson bracket, of the two dressed monopole operators of the unit coweights $\pm e_i$
at a vertex $i$, which we compute in \cref{app:unit-bracket} (for quivers without multiple edges or edge-loops, it is the classical limit of the relation between $E_i(z)$ and $F_i(u)$ in the shifted Yangian, cf.\ \cite[Th. 4.5]{KWWY14}).

\begin{Corollary}\label{cor:no-zero-dim-leaves-bad}
Suppose that the support of $\Bv$ is connected with at least two vertices, that the quiver carries no symmetrizers, and that $\deg\omega_{e_i}\leq 1$ for some vertex $i$ with $v_i>0$, that is, $(C\Bv)_i\geq c_{ii}-1$.
Then $\M(\PGL_{\Bv},\bfN_{\Bv})$ has no zero-dimensional leaves, and $\M(\GL_{\Bv},\bfN_{\Bv})$ has no two-dimensional leaves.
\end{Corollary}

\begin{proof}
By \cref{lem:unit-bracket-PGL}, there are functions $E,F$ on $\M(\PGL_{\Bv},\bfN_{\Bv})$ whose bracket $\{E,F\}$ is a non-zero constant.
So the Hamiltonian vector field of $F$ vanishes nowhere, and $\M(\PGL_{\Bv},\bfN_{\Bv})$ has no zero-dimensional leaves.
Finally, \cref{lem:unfaithful} shows that the two-dimensional leaves of $\M(\GL_{\Bv},\bfN_{\Bv})$ are the images of the leaves $\{p\}\times\M(\bar{G}^0,0)$ for the zero-dimensional leaves $p$ of $\M(\PGL_{\Bv},\bfN_{\Bv})$ (cf. the proof of \cref{thm:leaf-bijection}), so there are none.
\end{proof}

More generally, every leaf $L$ gives a decomposition $\Bv=\Bv^{(1)}+\cdots+\Bv^{(d)}$, induced by a generic point of $U_L$ as in \cref{cor:quiver-good-leaves}, with $\dim L=2d-2$.
A summand $\Bv^{(i)}$ not in $\Sigma_0$ can only appear if $\M(\PGL_{\Bv^{(i)}},\bfN_{\Bv^{(i)}})$ has a zero-dimensional leaf.
By \cref{cor:no-zero-dim-leaves-bad} (or directly for a single vertex), this forces $C\Bv^{(i)}\leq0$. By \cref{prop:nonneg-monopole-degree}, either $\Bv^{(i)}$ is a multiple of the null coroot of an affine subquiver or of the unit vector at a vertex with one edge-loop, or the residual theory is ugly. \Cref{thm:ugly-splitting} excludes the ugly case. Zero-dimensional leaves occur for affine type A and for the Jordan quiver (\cref{lem:affine-A-one-leaf,ex:bad}).
\subsection{Quivers with symmetrizers}\label{subsubsec:quivers-symmetrizers}

For a symmetrizable generalized Cartan matrix, we have a corresponding Coulomb branch with symmetrizers.
The full classification from \cref{subsec:leaves-and-flats,subsec:generic-fibers} does not apply directly, especially the reduction to zero-dimensional leaves.
However, the Coulomb branch has finitely many leaves (\cref{subsec:background-Coulomb}), and \cref{lem:slice-ours} holds with symmetrizers, so \cref{lem:leaf-from-Levi} still holds, as does the upper bound in \cref{lem:leaf-gives-flat}, which already constrains the possibilities considerably.

We first record two facts about a single dimension vector $\Bv\neq0$, with support $I_{\Bv}$.
\begin{Lemma}\label{lem:no-zero-dim-leaves}
    The variety $\M(\GL_{\Bv}, \bfN_{\Bv})$ has no zero-dimensional leaves.
    If the support of $\Bv$ is connected then the weight arrangement of $(\GL_{\Bv},\bfN_{\Bv})$ has a unique one-dimensional flat, unless $\Bv=ke_j$ with $k\geq 2$ and $j\in I$ a vertex without loops.
\end{Lemma}
\begin{proof}
    The Coulomb branch $\M(G,\bfN)$ always carries an action of the dual torus $G_{\ab}^{\vee}$ of $G_{\ab}=G/[G,G]$, and the weight of a monopole operator is exactly the element of $\pi_1(G_{\ab})$ given by the cocharacter defining that operator.
    In the case of $\GL_{\Bv}$, we have $G_{\ab}=\Gm^{I_{\Bv}}$.  
    Let $k'$ be the least common multiple of the symmetrizers $d_j$ for $j\in I_{\Bv}$, and let $\nu$ be the central cocharacter whose component in $\LG_k$ is the scalar matrix $(k'/k)I$ (where $G_k=\prod_{d_j=k}GL_{v_j}$, as in \cite[Section~2.4.3]{websterGeometryCoulomb2026}), so that $\mathbf{s}\nu$ is $k'$ times the diagonal scalars.
    Every weight of $\bfN_{\Bv}$ is a difference of two coordinates, so it pairs to zero with $\mathbf{s}\nu$; and $k'$ is the smallest factor making the components $k'/k$ integral, so $\nu$ is primitive.
    The corresponding monopole operator has non-zero weight under the $G_{\ab}^{\vee}$-action, namely $k'v_j/d_j$ for $j\in I_{\Bv}$, so it transforms non-trivially under a one-dimensional subtorus $F\subset G_{\ab}^{\vee}$.

    Since $\nu$ is central and $\mathbf{s}\nu$ pairs to zero with every weight of $\bfN_{\Bv}$, the elements $e^{\pm\nu}$ satisfy the conditions of \cite[Definition~2.41]{websterGeometryCoulomb2026} with $f=1$, and the formula for $r^{\BFN}_{\pm\nu}$ in the proof of \cite[Theorem~2.45]{websterGeometryCoulomb2026} has no Euler-class factors, so the monopole operator corresponding to $\nu$ is just $e^{\nu}$, and $r_{\nu}r_{-\nu}=1$.
    In particular, $r_\nu$ is nowhere vanishing.
    The action of $F$ is Hamiltonian, with moment map a central linear function $h$, and $\{h,r_\nu\}$ is a non-zero multiple of $r_\nu$, since $r_\nu$ has non-zero $F$-weight.
    So $h$ is non-constant on every leaf, and in particular there are no zero-dimensional leaves.

    The second sentence is just the fact that if $\Bv$ has connected support and is not of that form, then the intersection of all weight hyperplanes is a 1-dimensional space, so this is the unique one-dimensional flat.
\end{proof}
Let $L$ be a leaf of $\M(\GL_{\Bv},\bfN_{\Bv})$.
Choosing a lift $\lambda\in\LT$ of a generic point of $U_L$ determines a decomposition of $\Bv$ as a sum of dimension vectors: $\Bv^{(i)}$ records, at each vertex, the multiplicity of the $i$th distinct value of the coordinates $\lambda_j^a$; we say that $L$ corresponds to this decomposition.
\begin{Proposition}\label{prop:quiver-symmetrizer-leaves}\hfill
\begin{enumerate}
    \item There is a leaf in $\M(\GL_{\Bv}, \bfN_{\Bv} )$ corresponding to the decomposition $\Bv=\Bv^{(1)}+\cdots +\Bv^{(d)}$ if and only if $\M(\GL_{\Bv^{(i)}}, \bfN_{\Bv^{(i)}} )$ has a two-dimensional leaf for each $i$.
    Such a leaf must lie over the flat given by the product of the unique one-dimensional flats in each factor.
    \item If every monopole operator of $\M(\GL_{\Bv},\bfN_{\Bv})$ whose cocharacter is not a multiple of the cocharacter $\nu$ of the proof of \cref{lem:no-zero-dim-leaves} has degree at least $2$, then $\M(\GL_{\Bv},\bfN_{\Bv})$ has a unique two-dimensional leaf.
    Without symmetrizers, this condition is equivalent to $\Bv\in\Sigma_0$.
\end{enumerate}
\end{Proposition}
\begin{proof}
    (1) Let $L$ be a leaf corresponding to a decomposition $\Bv=\Bv^{(1)}+\cdots+\Bv^{(r)}$, and let $2d=\dim L$.
    The \'etale chart of \cref{lem:slice-ours} at $\lambda$ shows that $L$ arises from a $2d$-dimensional leaf $L'$ of the Coulomb branch of $(\Gl,\Nl)$, where $\Gl=\prod \GL_{\Bv^{(i)}}$ and $\Nl=\bigoplus_i \bfN_{\Bv^{(i)}}$.
    This Coulomb branch factors as a product over the summands:
    \[\M(\Gl, \Nl) =\prod_i \M(\GL_{\Bv^{(i)}}, \bfN_{\Bv^{(i)}} ),\]
    so $L'$ is a product of $r$ leaves, one in each factor, whose dimensions add up to $2d$.
    Each $\Bv^{(i)}$ has connected support: otherwise the coordinates $\lambda_j^a$ indexed by $\Bv^{(i)}$ would not stay equal along $L'$.  Similarly, no $\Bv^{(i)}$ is $ke_j$ with $k>1$ at a vertex $j$ without loops: the corresponding factor would be $\M(\GL_{k},0)$, whose single leaf dominates $\mathbb A^k/S_k$.
    We can apply \cref{lem:no-zero-dim-leaves} to each factor: $U_\lambda$ is the product of the one-dimensional flats of the factors, so $\dim U_\lambda=r$, and each factor of $L'$ has positive even dimension, so $2d\geq 2r$.
    On the other hand, the upper bound in the proof of \cref{lem:leaf-gives-flat} (with translations by $\mathbf{s}\mu$) gives $2d=\dim L'\leq 2\dim U_\lambda=2r$.
    Hence $r=d$.
    Thus the $d$ factors of $L'$ have positive even dimensions adding up to $2d$, which is only possible if they are all two-dimensional, which proves the `only if' direction and the last sentence.

    Conversely, for each $i$, let $L_i$ be a two-dimensional leaf of $\M(\GL_{\Bv^{(i)}}, \bfN_{\Bv^{(i)}})$.
    The equality $r=d$ above, applied to $L_i$ with $d=1$, shows that its decomposition has a single summand, that is, a generic point of the image of $L_i$ has all its coordinates equal, so this image lies in the one-dimensional flat of that factor.
    It is not a point, since the moment map $h$ of the subtorus $F$ is non-constant on every leaf, by the proof of \cref{lem:no-zero-dim-leaves}.
    Hence the image of $L_i$ is dense in that flat, and the product of the $L_i$ is a leaf of $\M(\Gl,\Nl)$ whose image is dense in the product flat $U_\lambda/W_\lambda$; by \cref{lem:leaf-from-Levi} it gives a leaf of $\M(\GL_{\Bv}, \bfN_{\Bv})$ corresponding to the decomposition.

    (2) Write $\M=\M(\GL_{\Bv},\bfN_{\Bv})$.
    Under the hypothesis, the coordinate ring of $\M$ is non-negatively graded and its functions of degree $\leq 1$ are $\C[r_{\nu},r_{-\nu}]$, so the fixed locus of the natural $\Gm$-action is the curve $\operatorname{Spec}\C[r_{\nu},r_{-\nu}]\cong\Gm$.
    At each point of this curve the Poisson tensor has rank exactly $2$.
    Indeed, the bracket of homogeneous functions $f$ and $g$ has degree $\deg f+\deg g-2$, so it vanishes on the curve unless $\deg f+\deg g=2$; as there are no functions of degree $1$, the Poisson tensor there pairs $dr_{\nu}$ with the differentials of functions of degree $2$ and nothing else, so its rank is at most $2$.
    It is non-zero, since $\{h,r_{\nu}\}$ is a non-zero multiple of $r_{\nu}$ for the moment map $h$ of the proof of \cref{lem:no-zero-dim-leaves}.
    Since the flow of $h$ moves along the curve, the curve lies in a single $2$-dimensional leaf $L_0$.
    Since $\M$ has finitely many leaves (\cref{subsec:background-Coulomb}), every $2$-dimensional leaf is $\Gm$-stable, with limit points on the curve, so its closure meets $L_0$, and hence it equals $L_0$.
    Without symmetrizers, the multiples of $\nu$ are the cocharacters of the diagonal scalars, so the hypothesis says that $(\PGL_{\Bv},\bfN_{\Bv})$ is good, which is equivalent to $\Bv\in\Sigma_0$ by \cref{lem:quiver-good-Sigma0}.
\end{proof}

In the case with symmetrizers, there does not seem to be a similarly clean combinatorial criterion for the good condition, let alone the existence of a two-dimensional leaf.
For completeness, we include a discussion of (weak) conicity.

The degree function for monopole operators in a quiver theory with symmetrizers is a piecewise-linear function \cite[\S 2(iii), \S C(v)]{nakajimaCoulombBranches2021}
\[\wp(\gamma) = -\sum_{i \in I} c_{ii}\sum_{a< b} |\gamma_i^a-\gamma_i^b|  + \sum_{\{i,j\} : i\neq j,\ c_{ij} < 0} \sum_{a=1}^{v_i} \sum_{b=1}^{v_j} \bigl|c_{ij}\,\gamma^b_j - c_{ji}\,\gamma^a_i\bigr|\]
on the space of dominant cocharacters $\gamma = (\gamma^1_i \geq \cdots \geq \gamma^{v_i}_i)_{i \in I}$, where $c_{ii}=2-2g_i$ for $g_i$ edge-loops at $i$ (Nakajima--Weekes have $c_{ii}=2$, and then $\wp$ is $2\Delta(\gamma)$ in their notation).
We write $D=\operatorname{diag}(d_i)$, where the symmetrizers satisfy $d_ic_{ij}=d_jc_{ji}$ as in \cite[\S 1]{nakajimaCoulombBranches2021}, so that $CD^{-1}$ is symmetric.\notation{$D,d_i$}{Symmetrizers: $D=\operatorname{diag}(d_i)$ with $d_ic_{ij}=d_jc_{ji}$}
Since $c_{ij}\gamma_j^b-c_{ji}\gamma_i^a=\frac{c_{ij}}{d_j}(d_j\gamma_j^b-d_i\gamma_i^a)$, the function $\wp$ is linear on each chamber cut out by the hyperplanes $\gamma_i^a=\gamma_i^b$ and $d_i\gamma_i^a=d_j\gamma_j^b$.
\notation{$\wp$}{Degree function for monopole operators of a quiver gauge theory with symmetrizers}

When trying to determine whether a quiver theory with symmetrizers is (weakly) conical, the most natural monopole operators to consider are those that lie on rays that are faces of the chambers where the degree function is linear;  if any monopole operator has negative degree, then $\wp$ must be negative on some such ray.  
Each such ray corresponds to a decomposition $\Bv=\Bm+\Bn$, where $m_i$ coordinates of the cocharacter are positive and $n_i$ coordinates are zero.
In the symmetric case, we would take all non-zero coordinates to be 1 (which gives $\omega_{\Bm}$), but in general, we consider the cocharacter $\pi_{\Bm}$ whose components at vertex $i$ are $\pi/d_i$ with multiplicity $m_i$ and $0$ with multiplicity $n_i$, for $\pi\in\mathbb{Q}_{>0}$.
\notation{$\pi_{\Bm}$}{Rational cocharacter with components $\pi/d_i$ (multiplicity $m_i$) and $0$ (multiplicity $n_i$) at vertex $i$}

We can write any dominant integral cocharacter $\gamma$ as a sum of these:  let $\pi$ be the maximum value of $d_i\gamma^a_i$ over all $i,a$, let $\pi'$ be the second largest value of $d_i\gamma^a_i$, and let $m_i$ be the number of indices $a$ with $d_i\gamma_i^a=\pi$; then $\gamma-(\pi-\pi')_{\Bm}$ is still dominant (note that we have not shown it is integral).
Repeating this process, we can write $\gamma$ as a sum of cocharacters of the form $\pi_{\Bm}$, plus a final term proportional to $\pi_{\Bv}$ (possibly with a non-positive coefficient), on which every term of $\wp$ vanishes; these will all lie on faces of the same chamber where $\wp$ is linear, so we can compute $\wp(\gamma)$ as the sum of the contributions from these cocharacters.

We can then compute the degree of the corresponding monopole operator as follows:
\begin{Lemma}\label{lem:face-cochar-degree}
Let $\Bv=\Bm+\Bn$ with $\Bm,\Bn\in\mathbb{N}^I$.
Then
\[\wp(\pi_{\Bm}) = -\pi\,\Bm^\top C D^{-1}\,\Bn.\]
\end{Lemma}
\begin{proof}
In the formula for $\wp(\pi_{\Bm})$, the $m_i n_i$ mixed pairs at vertex $i$ contribute $-\pi(c_{ii}/d_i)m_i n_i$. Across an edge $\{i,j\}$ only the $m_i n_j+m_j n_i$ mixed pairs contribute, each with value $-\pi c_{ij}/d_j=-\pi c_{ji}/d_i$. Summing gives $-\pi\,\Bm^\top CD^{-1}\Bn$.
\end{proof}

\begin{Proposition}\label{prop:nonneg-monopole-degree}
    The Coulomb branch $\M(\GL_{\Bv},\bfN_{\Bv})$ is weakly conical if and only if, for every decomposition $\Bv=\Bm+\Bn$ with $\Bm,\Bn\in \mathbb{N}^I$, we have $\Bm^{\top}CD^{-1}\Bn\leq 0$.
    This holds if $C^{\top}\Bv\leq 0$, and fails if $(C^{\top}\Bv)_i>c_{ii}$ for some $i$ with $v_i>0$.
    If $C^{\top}\Bv\leq 0$ and $\supp(\Bv)$ is connected, then the fixed locus of the natural $\Gm$-action has dimension $>1$ if and only if $(C^{\top}\Bv)_i=0$ for every $i\in\supp(\Bv)$ and $\Bv$ is not primitive, in which case the support of $\Bv$ is an affine Dynkin diagram or the Jordan quiver, and $\Bv=k\delta^{\vee}$ for an integer $k\geq 2$, where $\delta^{\vee}$ is the primitive null coroot.
\end{Proposition}
\begin{proof}
We may assume that the support $\supp(\Bv)$ is equal to the quiver; for the last claim we assume it is connected (in general the fixed locus has dimension at least the number of connected components).
Let $S=CD^{-1}$, so $S$ is a symmetric matrix with $S_{ij}\leq 0$ for $i\neq j$, $S_{ii}=c_{ii}/d_i$ and $(S\Bv)_i=(C^{\top}\Bv)_i/d_i$.
By the chamber decomposition above, weak conicity is equivalent to $\wp(\pi_{\Bm})\geq0$ for every $\Bm\leq\Bv$: each such cocharacter is integral after scaling $\pi$ by a common multiple of the $d_i$. By \cref{lem:face-cochar-degree}, this is the first claim.
Taking $\Bm=e_i$ gives $-\Bm^{\top}S\Bn=S_{ii}-(S\Bv)_i=(c_{ii}-(C^{\top}\Bv)_i)/d_i$, so weak conicity fails if $(C^{\top}\Bv)_i>c_{ii}$.
For sufficiency, put $p_i=m_i/v_i$, so $n_i/v_i=1-p_i$.
Since $p_i(1-p_j)+p_j(1-p_i)=(p_i-p_j)^2+p_i(1-p_i)+p_j(1-p_j)$, the symmetry of $S$ gives
\[
-\Bm^{\top}S\Bn
=\sum_{i<j}(-S_{ij})v_i v_j(p_i-p_j)^2
 +\sum_i\frac{m_i n_i}{v_i}\bigl(-(S\Bv)_i\bigr).
\]
Both terms are non-negative when $C^\top\Bv\leq0$.

  Since $\M(\GL_{\Bv},\bfN_{\Bv})$ is weakly conical, its coordinate ring is non-negatively graded, so the fixed locus is the spectrum of the degree-$0$ subring.
  We always have a copy of $\C[r_{\nu},r_{-\nu}]$ generated by the monopole operators of the primitive integral cocharacters $\pm\nu$ on the line through $\pi_{\Bv}$, as in the proof of \cref{lem:no-zero-dim-leaves}.
  Assume now that some monopole operator whose cocharacter is not proportional to $\pi_{\Bv}$ has degree 0.
  Writing its cocharacter as a sum of cocharacters $\pi_{\Bm}$ on which $\wp$ is additive, as above, and using that each summand has non-negative degree, we see that there must be such an operator of the form $\pi_{\Bm}$ for some $\Bm$.
  Since both terms in the formula above are non-negative, they must both vanish.
  As the support of $\Bv$ is connected, the first term vanishes only if $m_i/v_i=m_j/v_j$ for all $i,j$ in the support of $\Bv$, so $\Bm=p \Bv,\Bn= (1-p)\Bv $ for some $p\in (0,1)$.
  Since all entries of $\Bm$ and $\Bn$ are positive, the second term can only vanish if $C^{\top}\Bv=0$.

   By the Trichotomy Theorem \cite[Th. 4.3]{kacInfinitedimensionalLie1990}, which imposes no condition on the diagonal, the restriction of $C^{\top}$ to the (connected) support of $\Bv$ is of affine type, so $\Bv=k\delta^{\vee}$ for some $k\geq 1$.
   If there is no loop on the support, the classification \cite[Th. 4.8]{kacInfinitedimensionalLie1990} (Tables Aff 1--3) shows that the support is an affine Dynkin diagram; otherwise it is the Jordan quiver, since a looped vertex $i$ has $c_{ii}\leq0$, so $(C^{\top}\Bv)_i=0$ forces $c_{ii}=0$ and no neighbors.
   Since $\Bm=p\Bv$ is integral with $0<p<1$, we have $k\geq 2$.
   Conversely, if $\Bv=k\delta^{\vee}$ with $k\geq 2$, then $\pi_{\delta^{\vee}}$ has degree zero and is not proportional to $\pi_{\Bv}$, so the degree-zero monopole operators span a subring of dimension at least $2$, and the fixed locus has dimension $>1$.
\end{proof}

The decomposition of leaves into summands in \cref{prop:quiver-symmetrizer-leaves}, and in the symmetrizer-free case above, matches the ``fission'' and ``decay'' description of leaves of quiver gauge theories discussed by Bourget--Sperling--Zhong in the section on the algorithm in \cite{bourgetDecayFission2024}; ``decay'' refers to the case where some of the vectors $\Bv^{(i)}$ are unit vectors $e_j$, so the corresponding factor $\M(\PGL_{e_j},\bfN_{e_j})$ of the transverse slice is just a point (in the setting of \cref{prop:quiver-symmetrizer-leaves}, the factor $\M(\GL_{e_j},\bfN_{e_j})\cong\mathbb{A}^1\times\Gm$ is a single two-dimensional leaf), while ``fission'' refers to a decomposition into multiple (an)isotropic vectors, so the Coulomb branch of the corresponding Levi subgroup splits as a non-trivial product.
In that paper, a theory of the form $\M(\GL_{\Bv}, \bfN_{\Bv} )$ is expected to have a two-dimensional leaf exactly when, in our notation, (a) $C^{\top}\Bv\leq 0$, (b) the entries of $\Bv$ sum to at least $2$, and (c) there is no node $i$ with $v_i=1$ (long, that is with $d_i$ maximal, in the presence of symmetrizers) such that $C^{\top}(\Bv-e_i)$ vanishes at every node $j\neq i$ in the support of $\Bv$.
(Their matrix $A$ is $-C^{\top}$, and we read their $\tilde K_j=K_i-\delta_{i,j}$ as $\tilde K=K-e_i$, imposing the balance equation on the remaining support.)  These conditions are not adequate to determine the correct list of theories with two-dimensional leaves: \cref{rem:ugly-no-affine} gives an example satisfying all three for which the corresponding theory $(\PGL_{\Bv}, \bfN_{\Bv})$ is ugly.
 In \cite[Def. 2]{bourgetClassifyingIsolated2025}, Bourget--Lamouret--Soys\"uren--Sperling
give an updated set of candidates, which they call quasi-good quivers.  
 \begin{enumerate}[label=(\roman*)]
    \item 
 \cite[Def.~2(i)]{bourgetClassifyingIsolated2025} requires the Hilbert series after removing the scalar factor to be non-constant, which excludes the point arising from a unit vector at a loopless vertex. The candidates in this first group satisfy the following goodness condition.
 If we have no symmetrizers, then this is just the condition that $(\PGL_{\Bv}, \bfN_{\Bv})$ is good, but in the symmetrizer case, there is no natural way to remove the kernel of $\GL_{\Bv}\to \PGL_{\Bv}$.
 Instead, our replacement for goodness is the condition (*) that any monopole operator whose cocharacter is not a rational multiple (of either sign) of $\pi_{\Bv}$ has degree at least $2$.

When this is satisfied, there is a unique $2$-dimensional leaf, which contains the curve $\operatorname{Spec}\C[r_{\nu},r_{-\nu}]$ and lies over the one-dimensional flat spanned by $\mathbf{s}\nu$, for the cocharacter $\nu$ of the proof of \cref{lem:no-zero-dim-leaves} (see the proof of \cref{prop:quiver-symmetrizer-leaves}(2)).
    \item The second group of candidates (Def. 2(ii) in their terminology) consists of the cases where the support of $\Bv$ is affine and $\Bv$ is a positive integer multiple of the primitive null coroot $\delta^{\vee}$, or where the support of $\Bv$ is a Jordan quiver and $v>1$. 
 \end{enumerate}
If $\M(\GL_{\Bv},\bfN_{\Bv})$ is weakly conical and the fixed locus of its natural $\Gm$-action has dimension $1$ (in the no symmetrizer case, this is equivalent to $(\PGL_{\Bv}, \bfN_{\Bv})$ being conical), then every monopole operator whose cocharacter is not a multiple of the cocharacter $\nu$ in the proof of \cref{lem:no-zero-dim-leaves} has degree at least $1$, and the fixed locus is the curve $\operatorname{Spec}\C[r_{\nu},r_{-\nu}]$.
If no monopole operator of positive degree has degree $1$, then condition (*) is satisfied, so there is a unique two-dimensional leaf.
On the other hand, if two functions of degree $1$ have non-zero bracket, then we may take them homogeneous for the torus $F$ of the proof of \cref{lem:no-zero-dim-leaves}, so that their bracket is a non-zero multiple of a power of $r_{\nu}$; then every leaf meeting the curve has dimension at least $4$, and there is no two-dimensional leaf.
If $\supp(\Bv)$ is disconnected, then $\M(\GL_{\Bv},\bfN_{\Bv})$ is a product of at least two factors, none of which has zero-dimensional leaves by \cref{lem:no-zero-dim-leaves}, so it has no two-dimensional leaves.

It seems likely that in the symmetrizer setting, \cref{thm:ugly-splitting} holds, with effectively the same proof.
Unfortunately, the sphere trace and its positivity have not been studied for Coulomb branches with symmetrizers, so verifying all the details of the proof would be quite difficult.

Thus \cref{prop:nonneg-monopole-degree} shows that:
\begin{Corollary}\label{cor:weakly-conical-two-dim-leaf}
   Consider a quiver gauge theory with symmetrizers, given by Cartan matrix $C$ and dimension vector $\Bv$, and assume the following analogue of \cref{thm:ugly-splitting}(1): if $\M(\GL_{\Bv},\bfN_{\Bv})$ is weakly conical, the fixed locus of its natural $\Gm$-action has dimension $1$, and it has non-zero functions of degree $1$, then some two functions of degree $1$ have non-zero bracket.
   If $C^{\top}\Bv\leq 0$ and $\M(\GL_{\Bv},\bfN_{\Bv})$ has a two-dimensional leaf, then $(\GL_{\Bv},\bfN_{\Bv})$ satisfies (*) or is of the form (ii) above.
\end{Corollary}
Thus \cref{prop:quiver-symmetrizer-leaves} and the following conjecture would give a bijection between the leaves of $\M(\GL_{\Bv},\bfN_{\Bv})$ and the decay and fission products of the corresponding quiver (the summands $\Bv^{(i)}$ that are unit vectors accounting for decay), as in \cite[Conj. 1]{bourgetClassifyingIsolated2025}.
That conjecture is stated for the Coulomb branch with a central $U(1)$ removed, whose leaves can differ (compare \cref{cor:unfaithful,ex:adjoint}), and as an isomorphism of posets.
By \cref{lem:closure-relation}, if $L\subset\overline{L'}$, then the decomposition attached to $L'$ refines that attached to $L$, but the converse would need a further argument (in the symmetrizer-free case, when every summand of the decomposition attached to $L$ lies in $\Sigma_0$, it is \cref{lem:closure-relation}(2)).
\begin{Conjecture}\label{conj:two-dim-leaf}
    The Coulomb branch $\M(\GL_{\Bv},\bfN_{\Bv})$ has a $2$-dimensional leaf (recall that it never has zero-dimensional leaves) if and only if it satisfies condition (*) or is of the form (ii) above; in each case, it has a unique such leaf.
    In particular, if $\M(\GL_{\Bv},\bfN_{\Bv})$ is not weakly conical, then it has no two-dimensional leaves.
\end{Conjecture}
When (*) holds, existence and uniqueness follow from \cref{prop:quiver-symmetrizer-leaves}(2), since (*) is exactly its hypothesis (the integral cocharacters proportional to $\pi_{\Bv}$ are the multiples of $\nu$).
For case (ii), this is confirmed in the Jordan quiver case by \cref{ex:adjoint}.
For affine type $A_{n-1}$ with $n\geq 2$ it follows from \cite[Th. 6.18, Prop. 6.20, Prop. 6.5(3)]{nakajimaCherkisBow2017}: these identify $\M(\GL_{k\delta^{\vee}},\bfN_{k\delta^{\vee}})$ with a chainsaw quiver variety (an open zastava space) and decompose it into pieces indexed by $0\leq j\leq k$, each the product of $S^{j}(\mathbb{A}^1\times\Gm)$ with a variety that is empty or of dimension $2n(k-j)$.
Once each symmetric power is stratified by multiplicities, the only two-dimensional stratum, and hence (cf. \cite[\S 4.3]{nakajimaCherkisBow2017}) the unique two-dimensional leaf, is the small diagonal $\mathbb{A}^1\times\Gm\subset S^{k}(\mathbb{A}^1\times\Gm)$.
More generally, when the support of $\Bv=k\delta^{\vee}$ is the affine Dynkin diagram of a simple group $G$ of type ADE, \cite[\S 3(vi), Th. 3.22]{BFNplus} identifies $\M(\GL_{\Bv},\bfN_{\Bv})$ with the open zastava space $\mathring{Z}^{\Bv}$ of the affine group $G_{\mathrm{aff}}$ (with $\Bv$ regarded as a positive combination of affine simple coroots), conditionally on the normality of $\mathring{Z}^{\Bv}$ assumed there, which is known in type A (see the proof of \cite[Th. 3.22]{BFNplus}).
This is a partial compactification of the moduli of $G$-bundles on $\mathbb{P}^2$ trivialized along a line $D_\infty$ with a $B$-structure along a second line $D_0$, whose point defects lie in $\mathbb{A}^1\times\Gm$ \cite[\S 9.1, Def. 9.2, \S 11.8]{bravermanUhlenbeckSpaces2007}, and it should possess a unique two-dimensional leaf given by the small diagonal in $S^{k}(\mathbb{A}^1\times\Gm)$.

Thus, when $C^{\top}\Bv\leq 0$, it seems to be mostly a matter of carefully tracing through the literature to confirm existence and uniqueness in case (ii) of \cref{conj:two-dim-leaf}; its `only if' part also needs the ugly case to be ruled out, as in the hypothesis of \cref{cor:weakly-conical-two-dim-leaf}, which we do below only without symmetrizers.
Without symmetrizers, outside this case the only two-dimensional leaf is that of $\M(\GL_1,0)=T^*\Gm$, for $\Bv=e_j$ at a vertex $j$ without edge-loops, which satisfies (*).
Indeed, if the support of $\Bv$ is disconnected, then the identity component of the kernel of the action of $\GL_{\Bv}$ on $\bfN_{\Bv}$ contains the scalars of each connected component of the support, so it has rank at least $2$, and by \cref{lem:unfaithful} and the discussion after it every leaf has dimension at least $4$.
Suppose now that the support is connected and $C\Bv\not\leq 0$, so that $(C\Bv)_i\geq 1\geq c_{ii}-1$ for some vertex $i$, and $v_i>0$ since the off-diagonal entries of $C$ are non-positive.
If the support has at least two vertices, \cref{cor:no-zero-dim-leaves-bad} shows that there are no two-dimensional leaves.
If it is the single vertex $i$, then $c_{ii}v_i\geq 1$ forces $i$ to have no edge-loops, and $\M(\GL_{v_i},0)$ is smooth of dimension $2v_i$, so it has a two-dimensional leaf only for $v_i=1$.
Moreover, the `only if' direction of \cref{conj:two-dim-leaf} holds without symmetrizers.
If $\M(\GL_{\Bv},\bfN_{\Bv})$ has a two-dimensional leaf and $\Bv$ is not $e_j$ for a vertex $j$ without edge-loops, then the support of $\Bv$ is connected and $C\Bv\leq 0$ by the above, and \cref{prop:nonneg-monopole-degree} shows that either (ii) holds or every monopole operator whose cocharacter is not a multiple of $\nu$ has positive degree, so that $(\PGL_{\Bv},\bfN_{\Bv})$ is good, which is condition (*), or ugly.
In the ugly case the two-dimensional leaf would be the image of the product of the cone point of $\M(\PGL_{\Bv},\bfN_{\Bv})$ with $\M(\bar G^0,0)$,
which \cref{thm:ugly-splitting} rules out.
\subsection{Relation to Higgs branches}\label{subsubsec:quiver-Higgs}

Returning to the symmetrizer-free case, we write $G=\PGL_{\Bv}$ and $\bfN=\bfN_{\Bv}$ throughout this subsection.
We now consider the Nakajima quiver variety $\M_{\Higgs}(G,\bfN)$.  By \cite[Th. 1.9]{bellamySymplecticResolutions2021}, the leaves of $\M_{\Higgs}(G,\bfN)$ are determined by representation-type data.  
Identifying points of the variety $\M_{\Higgs}(G,\bfN)$ with the set of semi-simple representations of the preprojective algebra, 
this means that we fix the dimension vector of each simple summand that occurs, together with its multiplicity, that is, we record which pairs of summands with the same dimension vector are actually isomorphic.

Fix the unordered tuple $\Bv^{(*)}$ of dimension vectors of the simple summands, and write $\Bv=\sum_i p_i\Bv^{[i]}$ with distinct $\Bv^{[i]}\in\Sigma_0$. The resulting locally closed subset of $\M_{\Higgs}(G,\bfN)$ is $\prod_i S^{p_i}\M_i^\circ$, where $\M_i^\circ\subset\M_{\Higgs}(\PGL_{\Bv^{[i]}},\bfN_{\Bv^{[i]}})$ is the open subset of simple representations.
Its unique open leaf $L^{\Higgs}_{\Bv^{(*)}}$ consists of pairwise non-isomorphic summands of each dimension vector, except at a loopless vertex $j$, where there is only one simple of dimension $e_j$.
Lower-dimensional leaves occur precisely when $p_i>1$ for some isotropic or anisotropic $\Bv^{[i]}$ ($\langle\Bv^{[i]},\Bv^{[i]}\rangle\leq0$), equivalently, for some $\Bv^{[i]}$ other than a unit vector at a loopless vertex.

\begin{Proposition}\label{prop:quiver-bijection}
The correspondence $\CH$ induces an order-reversing bijection between the set of leaves $L^{\Higgs}_{\Bv^{(*)}}$ of $\M_{\Higgs}(G,\bfN)$ and the good leaves $L_{\Bv^{(*)}}$ of $\M(G,\bfN)$.
\end{Proposition}
\begin{proof}
First, we find when two such leaves are related by $\CH$.
The stabilizer in $\GL_{\Bv}$ of a generic point of the leaf $L^{\Higgs}_{\Bv^{(*)}}$ is a product of general linear groups:
\begin{enumerate}
\item For each vertex $j$ without loops, there is a factor $\GL_{p}$, where $p$ is the number of times the unit vector $e_j$ occurs in $\Bv^{(*)}$.
\item For each $\Bv^{(k)}$ which is not a unit vector at a vertex without loops, we have a factor of $\Gm=\GL_1$.  
\end{enumerate}
The torus of block scalar matrices in $\prod \GL_{\Bv^{(k)}}$ is a maximal torus of the stabilizer, so $\LT_x=\LT_{\Bv^{(*)}}$ for a generic point $x$ of $L^{\Higgs}_{\Bv^{(*)}}$, in the notation of \cref{cor:quiver-good-leaves}.  Thus, each gives a different flat in $\LT$, up to the action of $W$, and $(L,L^{\Higgs}_{\Bv^{(*)}})\in\CH$ if and only if $U_L$ is the image of $\LT_{\Bv^{(*)}}$.

In fact, this is a full list of the good flats in $\LT$, since a flat of a quiver theory is good if and only if every $\Bv^{(k)}$ lies in $\Sigma_0$, by \cref{lem:quiver-good-Sigma0}.  Every one of these good flats has a unique leaf lying over it by \cref{thm:leaf-bijection}, namely $L_{\Bv^{(*)}}$, so indeed we have the desired bijection, and it is order-reversing.
Indeed, by \cref{cor:quiver-good-leaves}, $L_{\Bv^{(*)}}\subset\overline{L_{\Bw^{(*)}}}$ if and only if $\Bw^{(*)}$ refines $\Bv^{(*)}$.
On the other hand, by \cite[Prop. 3.15]{bellamySymplecticResolutions2021}, one stratum by stabilizer type lies in the closure of another exactly when the stabilizer of the second is conjugate to a subgroup of the stabilizer of the first; comparing the tori of block scalar matrices, we can see that $L^{\Higgs}_{\Bv^{(*)}}\subset\overline{L^{\Higgs}_{\Bw^{(*)}}}$ if and only if $\Bv^{(*)}$ refines $\Bw^{(*)}$.
\end{proof}

On the Coulomb side, the good leaves $L_{\Bv^{(*)}}$ give a full list unless, for some summand $\mathbf{u}\notin\Sigma_0$ of a decomposition of $\Bv$, the theory $(\PGL_{\mathbf{u}},\bfN_{\mathbf{u}})$ has a zero-dimensional leaf.
By \cref{cor:no-zero-dim-leaves-bad,prop:nonneg-monopole-degree,thm:ugly-splitting}, this forces $\mathbf{u}=k\delta^{\vee}$ for an affine subquiver or a vertex with one edge-loop and some $k\geq 2$. Zero-dimensional leaves occur, for instance on a cycle (\cref{lem:affine-A-one-leaf}) or at a vertex with one edge-loop (\cref{ex:bad}).
However, a repeated anisotropic vector need not produce such a summand: for one vertex with two edge-loops and $\Bv=2e_1$, both $e_1$ and $2e_1$ lie in $\Sigma_0$, so $\M(G,\bfN)$ has only the two leaves $L_{(2e_1)}$ and $L_{(e_1,e_1)}$, while $\M_{\Higgs}(G,\bfN)$ has three.

We can recover the case of framed (i.e. Nakajima) quiver varieties by
the ``Crawley-Boevey trick'', starting with a quiver $I_0$ and adding one additional node $\infty$ to the quiver with $w_i$ arrows from the vertex $i\in I_0$ to $\infty$, and taking $v_{\infty}=1$.
In this case, there can only be one summand of the decomposition with support on $\infty$, so for that summand non-trivial symmetric powers of the space associated to these representations never occur.  

In the case where $I_0$ is a simply-laced Dynkin diagram, all isotropic or anisotropic elements of $\Sigma_0$ for $I$ have non-trivial support on the additional node $\infty$, since there are none supported on $I_0$.
On the other hand, a vector $\Bv'$ with $v'_{\infty}=1$ lies in $\Sigma_0$ if and only if \[\langle\alpha_i^{\vee}, \sum_{j\in I_0} v_j'\alpha_j \rangle\leq w_i\] for all $i\in I_0$.
We can describe this condition in terms of a dominant weight $\Lambda$ satisfying $\langle\Lambda, \alpha_i^{\vee}\rangle=w_i$ for all $i\in I_0$: it says that $\mu'=\Lambda-\sum_{i\in I_0} v'_i\alpha_i$ is a dominant weight.

Thus if we let $\mu=\Lambda-\sum_{i\in I_0} v_i\alpha_i$, then the elements of $\Sigma_0$ with support on $\infty$ that appear in the decomposition are in bijection with the dominant weights $\mu'$ satisfying $\Lambda \geq \mu'\geq \mu$, and any such $\mu'$ can be completed to a decomposition $\Bv^{(*)}$ of $\Bv$ by adding unit vectors in a unique way;
since every summand lies in $\Sigma_0$, the residual theories are good by \cref{lem:quiver-good-Sigma0}, so we have a unique leaf of $\M(G,\bfN)$ corresponding to each such $\mu'$.
Decompositions with a summand outside $\Sigma_0$ contribute no leaves, since their residual theories have no zero-dimensional leaves: a summand $\Bv'$ with $v'_{\infty}=1$ and $\mu'$ not dominant gives a generalized slice, and a non-unit summand supported on $I_0$ gives an open zastava space.
This classification is also proved directly by combining \cite[Th. 1.2]{muthiahSymplecticLeaves2023}, which shows that the open pieces of generalized slices are smooth, with \cite[Rem. 3.19]{BFNplus}.
\begin{Corollary}
    For a framed quiver gauge theory of type ADE, the leaves of $\M(G,\bfN)$ are classified by dominant weights $\mu'$ satisfying $\Lambda \geq \mu'\geq \mu$.
\end{Corollary}
If $\mu$ is dominant, then the same data classifies the leaves of $\M_{\Higgs}(G,\bfN)$, and the relation $\CH$ induces a bijection between the leaves of $\M(G,\bfN)$ and $\M_{\Higgs}(G,\bfN)$.

    In the case where $I_0$ is an $n$-cycle with $n\geq 2$, the picture is more complicated, but we know that the answer must match \cite[Th. 7.26]{nakajimaCherkisBow2017}.
Unlike in finite ADE type, the dimension vector $\delta=\delta^{\vee}$, which is constant with value $1$ on $I_0$, also lies in $\Sigma_0$.
\begin{Lemma}\label{lem:affine-A-one-leaf}
Let $I_0$ be an $n$-cycle with $n\geq 2$, and let $\Bv'$ be a non-zero dimension vector on $I_0$ with connected support.
Then $\M(\PGL_{\Bv'},\bfN_{\Bv'})$ has a zero-dimensional leaf if and only if:
\begin{enumerate}
\item  $\Bv'$ is a unit vector, in which case $\M(\PGL_{\Bv'},\bfN_{\Bv'})$ is a point; or 
\item $\Bv'$ is a multiple $k\delta$ of $\delta$, in which case the zero-dimensional leaves form a single $Z^{\vee}$-orbit, for the group $Z\cong \Z/k\Z$ of \cref{lem:unfaithful} with $G=\GL_{\Bv'}$.
\end{enumerate}
\end{Lemma}
\begin{proof}
Let $S$ be the support of $\Bv'$.
If $S$ is a single vertex $i$, then $(\PGL_{\Bv'},\bfN_{\Bv'})=(\PGL_{v'_i},0)$, whose Coulomb branch is a point if $v'_i=1$ and otherwise the universal centralizer of $SL_{v'_i}$, which is smooth of positive dimension and so has no zero-dimensional leaf.
Thus we can assume that $S$ has at least two vertices.
If $(C\Bv')_i>0$ for some $i$, then $i\in S$, since the off-diagonal entries of $C$ are non-positive, and $(C\Bv')_i\geq 1=c_{ii}-1$, so \cref{cor:no-zero-dim-leaves-bad} shows that there is no zero-dimensional leaf.
Otherwise $C\Bv'\leq 0$; since the affine Cartan matrix $C$ is positive semi-definite with kernel spanned by $\delta$, this forces $\Bv'=k\delta$.

By the discussion following \cref{conj:two-dim-leaf}, $\M(\GL_{k\delta},\bfN_{k\delta})$ has exactly one two-dimensional leaf, so by \cref{cor:unfaithful} the zero-dimensional leaves of $\M(\PGL_{k\delta},\bfN_{k\delta})$ exist and form a single $Z^{\vee}$-orbit.
Here $G^0$ is the group of diagonal scalars, and taking $H=\{(g_i)_i:\det g_j=1\}$ for a fixed vertex $j$ gives $Z\cong\Z/k\Z$.
\end{proof}

Now frame the cycle considered above, with level $\sum_{i\in I_0}w_i$.
When the level is at least $2$, we obtain elements of $\Sigma_0$ through $\infty$ from the dominant weights $\mu'$ satisfying $\Lambda \geq \mu'\geq \mu$, just as in the finite ADE case.
When the level is $1$, the dominant weights $\mu'\neq\Lambda$ with $\Lambda\geq\mu'\geq\mu$ are of the form $\Lambda-j\delta$ with $j\geq 1$, and the corresponding dimension vectors $e_\infty+j\delta$ are not in $\Sigma_0$, since $p(e_\infty+j\delta)=j=p(e_\infty)+j\,p(\delta)$; so only $\mu'=\Lambda$ gives an element of $\Sigma_0$ through $\infty$.
\begin{Lemma}\label{lem:affine-A-leaves}
Let $I_0$ be an $n$-cycle with $n\geq 2$, framed as above. Then the leaves of $\M(G,\bfN)$ are in bijection with the decompositions of $\Bv$ into 
\begin{enumerate}
\item multiples of $\delta$,
\item unit vectors at the vertices of $I_0$, and
\item 
one summand $\mathbf{u}=e_\infty+\Bv'$ through $\infty$, such that $\mu'=\Lambda-\sum_{i\in I_0}v'_i\alpha_i$ is dominant, and $\mu'=\Lambda$ if the level is $1$.
\end{enumerate}
\end{Lemma}
\begin{proof}
For a decomposition $\Bv=\sum_i\Bv^{(i)}$, the residual theory is the product of the theories $(\PGL_{\Bv^{(i)}},\bfN_{\Bv^{(i)}})$, and, choosing the complement $H$ of \cref{lem:unfaithful} factor by factor, $Z$ is the product of the groups $Z$ of the factors, so $Z^{\vee}$ acts factorwise on the product of the sets of zero-dimensional leaves.
By \cref{thm:leaf-bijection}, the decomposition therefore contributes a leaf exactly when every factor has a zero-dimensional leaf, and exactly one when, in each factor, these form a single orbit.
By \cref{lem:affine-A-one-leaf}, this holds for the factors supported on $I_0$ exactly when they are unit vectors or multiples of $\delta$.
For the summand $\mathbf{u}$ through $\infty$, if condition (3) holds, then $\mathbf{u}\in\Sigma_0$ by the discussion before the lemma, so its factor is good by \cref{lem:quiver-good-Sigma0} and has exactly one zero-dimensional leaf.
It remains to show that if (3) fails, then $\M(\PGL_{\mathbf{u}},\bfN_{\mathbf{u}})$ has no zero-dimensional leaf.
If $\mu'$ is not dominant, say $\langle\mu',\alpha_i^{\vee}\rangle<0$, then $(C\mathbf{u})_i=-\langle\mu',\alpha_i^{\vee}\rangle\geq 1\geq c_{ii}-1$, which forces $v'_i\geq 1$, so \cref{cor:no-zero-dim-leaves-bad} applies.
    If $\mu'$ is dominant, then (3) fails only at level $1$ with $\mu'\neq\Lambda$, that is, $\Bv'=j\delta$ with $j\geq 1$; for $j=1$ we have $(C\mathbf{u})_{\infty}=1=c_{\infty\infty}-1$, so \cref{cor:no-zero-dim-leaves-bad} applies again, and for $j\geq 2$ we have $C\mathbf{u}\leq 0$ and $C\mathbf{u}\neq 0$, so the fixed locus of $\M(\GL_{\mathbf{u}},\bfN_{\mathbf{u}})$ has dimension $1$ by \cref{prop:nonneg-monopole-degree}, $(\PGL_{\mathbf{u}},\bfN_{\mathbf{u}})$ is conical but not good, and \cref{thm:ugly-splitting} applies.
\end{proof}
\Cref{lem:affine-A-leaves} gives the same set of strata as \cite[Th. 7.26]{nakajimaCherkisBow2017} (part (2) if the level is $1$), with the partition $\underline{k}=(k_1,k_2,\ldots)$ given by the multiples $k_j\delta$ that appear and $\kappa=\mu'-|\underline{k}|\delta$, where $|\underline{k}|$ is the sum of the parts.
The slices agree as well: by \cref{cor:slice-to-leaf}, each summand $k_j\delta$ contributes the slice to a zero-dimensional leaf of $\M(\PGL_{k_j\delta},\bfN_{k_j\delta})$, which \cite[Th. 7.26]{nakajimaCherkisBow2017}, in the case $\underline{k}=(k_j)$ and $\kappa=\Lambda-k_j\delta$, identifies with the centered Uhlenbeck space $\mathcal{U}^{k_j}_{n}$.

   As discussed below \cref{conj:two-dim-leaf}, we expect that more general affine Dynkin diagrams will have similar features, but we believe that this should be confirmed in more detail before claiming it is established.

\appendix
\section{The bracket of unit monopole operators}\label{app:unit-bracket}
We consider a quiver with Cartan matrix $C=(c_{ij})$, without symmetrizers, and a dimension vector $\Bv$, as in \cref{sec:quiver-varieties}.
Fix a vertex $i$, let $n=v_i$, and let $g$ be the number of edge-loops at $i$, so that $c_{ii}=2-2g$.
We use the following notation.
\begin{enumerate}
    \item The coordinate weights of the torus $T$ of $\GL_{\Bv}$ are $w_{j,b}$, for $j\in I$ and $1\leq b\leq v_j$, so that $R=\Sym(\LT^*)=\C[w_{j,b}]$, and $e_{j,b}$ are the dual coordinate cocharacters.
    \item The roots at $i$ are the weights $w_{i,a}-w_{i,b}$ with $a\neq b$.
    \item The weights of $\bfN_{\Bv}$ pairing non-trivially with $e_{i,a}$ are $w_{j,b}-w_{i,a}$ for each arrow $i\to j$ with $j\ne i$, $w_{i,a}-w_{j,b}$ for each arrow $j\to i$ with $j\ne i$, and $w_{i,b}-w_{i,a}$, $w_{i,a}-w_{i,b}$ ($b\neq a$) for each edge-loop at $i$.
    \item $N_i$ is the number of these weights, counted with multiplicity, and $N_i^{\mathrm{out}}=\sum_{i\to j,\,j\neq i}v_j$ is the number of them coming from arrows out of $i$; thus $N_i=-\sum_{j\neq i}c_{ij}v_j+2g(n-1)$ and
    \[\deg\omega_{e_i}=c_{ii}-(C\Bv)_i=N_i-2(n-1).\]
    \item The monic polynomials
    \[Q_i(z)=\prod_{j\neq i}\prod_{b=1}^{v_j}(z-w_{j,b})^{-c_{ij}},\qquad R_i(z)=\prod_{a=1}^{n}(z-w_{i,a})\]
    in $z$, with coefficients in $R^W$, have degrees $N_i-2g(n-1)$ and $n$, and $R_i'$ is the $z$-derivative of $R_i$, so that $R_i'(w_{i,a})=\prod_{b\neq a}(w_{i,a}-w_{i,b})$.
\end{enumerate}

Let $\varpi_i=\omega_{e_i}=e_{i,1}$ be the coweight which is $1$ on $w_{i,1}$ and $0$ on the other coordinates, and let $\varpi_i^-=-e_{i,n}$ be the coweight which is $-1$ on $w_{i,n}$ and $0$ elsewhere.
Both are minuscule, $w_{i,n}^{p-1}\in R^{W_{\varpi_i^-}}$ and $w_{i,1}^{q-1}\in R^{W_{\varpi_i}}$, and we consider the dressed monopole operators
\[E_i^{(p)}=r_{\varpi_i^-}(w_{i,n}^{p-1}),\qquad F_i^{(q)}=r_{\varpi_i}(w_{i,1}^{q-1})\qquad(p,q\geq 1),\]
which, for quivers without multiple edges or edge-loops, are up to sign the classical limits of the corresponding generators of the shifted Yangian in \cite{weekesGeneratorsCoulomb2019}.
\notation{$E_i^{(p)},F_i^{(q)}$}{Dressed monopole operators of the unit coweights $-e_{i,n}$ and $e_{i,1}$ at the vertex $i$}In the localization embedding $\C[\M(\GL_{\Bv},\bfN_{\Bv})]\hookrightarrow \C(\LT)[\Tvee]^W$, the Atiyah--Bott formula of \cite[Prop. 6.6]{BFN} (see the proof of \cite[Proposition~3.13]{websterGeometryCoulomb2026}) and the formula for the abelian monopole operators in \cite[Section~2.2.5]{websterGeometryCoulomb2026} give (cf.\ the case $\hbar=0$ of \cite[(A.3)]{BFNplus})
\begin{equation}\label{eq:EF-abelianized}
E_i^{(p)}=\sum_{c=1}^{n}\frac{w_{i,c}^{p-1}\,f_{-e_{i,c}}}{(-1)^{n-1}R_i'(w_{i,c})}\,e^{-e_{i,c}},\qquad F_i^{(q)}=\sum_{c=1}^{n}\frac{w_{i,c}^{q-1}\,f_{e_{i,c}}}{R_i'(w_{i,c})}\,e^{e_{i,c}},
\end{equation}
since the roots $\alpha$ with $\alpha(e_{i,c})>0$ are the $w_{i,c}-w_{i,b}$, and those with $\alpha(-e_{i,c})>0$ are the $w_{i,b}-w_{i,c}$.
Here $f_{e_{i,c}}$ is the product of the weights $\varphi$ of $\bfN_{\Bv}$ with $\varphi(e_{i,c})=-1$, and $f_{-e_{i,c}}$ is the product of those with $\varphi(e_{i,c})=1$, so
\begin{equation}\label{eq:gamma-c}
\gamma_{i,c}:=\frac{f_{e_{i,c}}\,f_{-e_{i,c}}}{R_i'(w_{i,c})\cdot(-1)^{n-1}R_i'(w_{i,c})}=(-1)^{(g+1)(n-1)+N_i^{\mathrm{out}}}\,Q_i(w_{i,c})\,R_i'(w_{i,c})^{2g-2},
\end{equation}
the sign coming from the $N_i^{\mathrm{out}}+g(n-1)$ weights of the form $w_{j,b}-w_{i,c}$ or $w_{i,b}-w_{i,c}$.

\begin{Lemma}\label{lem:unit-bracket}
For all $p,q\geq 1$, writing $\partial_{i,c}=\partial/\partial w_{i,c}$, we have
\[\{E_i^{(p)},F_i^{(q)}\}=-\sum_{c=1}^{n}\partial_{i,c}\bigl(w_{i,c}^{p+q-2}\gamma_{i,c}\bigr).\]
If $\deg\omega_{e_i}\leq 1$ and $D=1-\deg\omega_{e_i}$, then $g\leq 1$ or $n=1$, and $\{E_i^{(1)},F_i^{(D+1)}\}$ is the constant $(-1)^{n+N_i^{\mathrm{out}}}$ if $g=0$ or $n=1$, and $(-1)^{N_i^{\mathrm{out}}+1}n$ if $g=1$.
\end{Lemma}
For a quiver without multiple edges or edge-loops, the second statement is the classical limit of the relation $[E_i^{(1)},F_i^{(D+1)}]=H_i^{(D+1)}=1$ in the shifted Yangian $Y_{\mu}$, $\mu=-\sum_jv_j\alpha_j$ \cite[Defs.~B.1 and B.2]{BFNplus}, under the homomorphism of \cite[Th.~B.18]{BFNplus} (for Dynkin quivers; \cite[Cor.~3.10]{weekesGeneratorsCoulomb2019} in general), which at $\hbar=0$ sends $E_i^{(p)}$ and $F_i^{(q)}$ to the functions we denote by the same symbols, up to sign.
The proof below is the case $\hbar=0$ of the proof of this relation in \cite[\S B.5.2]{BFNplus}, which follows \cite[Th.~4.5]{KWWY14}: the cross terms vanish there as well, our sum of derivatives is the limit of their sum of differences, and our residue computation replaces their partial fractions.
We repeat it because these results exclude multiple edges and edge-loops \cite[\S 1.4]{weekesGeneratorsCoulomb2019}.
Multiple edges only change the exponents in $Q_i$. Edge-loops put a factor $1-g$ on both cross terms, which still cancel, and change the power of $R_i'(w_{i,c})$ in $\gamma_{i,c}$, which gives the case $g=1$.
\begin{proof}
With the conventions of \cref{subsec:background-Coulomb}, $\{e^{\gamma},h\}=(\partial_{\gamma}h)e^{\gamma}$ for $h\in\C(\LT)$ and $\{e^{\gamma},e^{\gamma'}\}=0$, so for $A,B\in\C(\LT)$
\begin{equation*}
    \{e^{e_{i,c}}A,\ e^{-e_{i,c'}}B\}=e^{e_{i,c}-e_{i,c'}}\bigl(A\,\partial_{i,c}B+B\,\partial_{i,c'}A\bigr).
\end{equation*}
By \cref{eq:EF-abelianized}, $F_i^{(q)}=\sum_{c}e^{e_{i,c}}A_c$ and $E_i^{(p)}=\sum_{c}e^{-e_{i,c}}B_c$, where
\begin{equation*}
    A_c=\frac{w_{i,c}^{q-1}f_{e_{i,c}}}{R_i'(w_{i,c})},\qquad B_c=(-1)^{n-1}\frac{w_{i,c}^{p-1}f_{-e_{i,c}}}{R_i'(w_{i,c})}.
\end{equation*}
Let $c\neq c'$.
The factors of $A_c$ that involve $w_{i,c'}$ are the weight $w_{i,c'}-w_{i,c}$ in $f_{e_{i,c}}$, once for each of the $g$ edge-loops at $i$, and the factor $w_{i,c}-w_{i,c'}$ of $R_i'(w_{i,c})$; the same holds for $B_{c'}$ and $w_{i,c}$.
So
\begin{equation*}
    A_c=(w_{i,c}-w_{i,c'})^{g-1}A_c',\qquad B_{c'}=(w_{i,c'}-w_{i,c})^{g-1}B_{c'}',\qquad\text{with}\quad \partial_{i,c'}A_c'=0,\quad \partial_{i,c}B_{c'}'=0.
\end{equation*}
Hence
\begin{equation*}
    \partial_{i,c'}A_c=\frac{(1-g)A_c}{w_{i,c}-w_{i,c'}},\qquad \partial_{i,c}B_{c'}=\frac{(1-g)B_{c'}}{w_{i,c'}-w_{i,c}},
\end{equation*}
so the coefficient $A_c\,\partial_{i,c}B_{c'}+B_{c'}\,\partial_{i,c'}A_c$ of $e^{e_{i,c}-e_{i,c'}}$ in $\{F_i^{(q)},E_i^{(p)}\}$ vanishes.
The remaining terms give, by \cref{eq:gamma-c},
\begin{equation*}
    \{F_i^{(q)},E_i^{(p)}\}=\sum_c\bigl(A_c\,\partial_{i,c}B_c+B_c\,\partial_{i,c}A_c\bigr)=\sum_c\partial_{i,c}(A_cB_c)=\sum_c\partial_{i,c}\bigl(w_{i,c}^{p+q-2}\gamma_{i,c}\bigr),
\end{equation*}
which is the first claim.

Now suppose that $D\geq 0$, so that $\{E_i^{(1)},F_i^{(D+1)}\}=-\sum_c\partial_{i,c}\bigl(w_{i,c}^{D}\gamma_{i,c}\bigr)$.
If $g\geq 2$ and $n\geq 2$, then $N_i\geq 2g(n-1)\geq 4(n-1)>2n-1$, so $\deg\omega_{e_i}=N_i-2(n-1)>1$, which is excluded.
If $g=0$ or $n=1$, then $\deg Q_i=N_i$ and, by \cref{eq:gamma-c},
\begin{equation*}
    \gamma_{i,c}=\varepsilon\,\frac{Q_i(w_{i,c})}{R_i'(w_{i,c})^2},\qquad \varepsilon=(-1)^{n-1+N_i^{\mathrm{out}}}.
\end{equation*}
Write $R_i(t)=(t-w_{i,c})R_{i,c}(t)$; the coefficients of $Q_i$ and $R_{i,c}$ do not involve $w_{i,c}$, and $R_{i,c}(w_{i,c})=R_i'(w_{i,c})$, so
\begin{equation*}
    \partial_{i,c}\bigl(w_{i,c}^{D}\gamma_{i,c}\bigr)=\varepsilon\,\frac{d}{dt}\Big[\frac{t^{D}Q_i(t)}{R_{i,c}(t)^2}\Big]_{t=w_{i,c}}=\varepsilon\operatorname{Res}_{t=w_{i,c}}\frac{t^{D}Q_i(t)}{R_i(t)^2}\,dt.
\end{equation*}
Since $D+N_i-2n=-1$, we have
\begin{equation*}
    \frac{t^{D}Q_i(t)}{R_i(t)^2}=t^{-1}\bigl(1+O(t^{-1})\bigr)
\end{equation*}
at $t=\infty$, so the residues above sum to $\varepsilon$, as the residues of a rational differential sum to zero.
If $g=1$, then $\gamma_{i,c}=(-1)^{N_i^{\mathrm{out}}}Q_i(w_{i,c})$ by \cref{eq:gamma-c}, and $t^{D}Q_i(t)$ is monic of degree $D+N_i-2(n-1)=1$, so
\begin{equation*}
    \sum_c\partial_{i,c}\bigl(w_{i,c}^{D}\gamma_{i,c}\bigr)=(-1)^{N_i^{\mathrm{out}}}n.\qedhere
\end{equation*}

\end{proof}

\begin{Lemma}\label{lem:unit-bracket-PGL}
Suppose that $v_i>0$, that $v_{j}>0$ for some vertex $j\neq i$, and that $\deg\omega_{e_i}\leq 1$.
Then there are functions $E,F$ on $\M(\PGL_{\Bv},\bfN_{\Bv})$ whose Poisson bracket is a non-zero constant.
\end{Lemma}

\begin{proof}
Choose a vertex $j_0\neq i$ with $v_{j_0}>0$ and put $\bar w_{j,b}=w_{j,b}-v_{j_0}^{-1}\sum_{b'}w_{j_0,b'}$ for all coordinates.
The $\bar w_{j,b}$ span the weights vanishing on the Lie algebra $\mathfrak{z}$ of the diagonal scalars, that is, the linear functions on the Lie algebra of the torus of $\PGL_{\Bv}$, and the $\bar w_{i,a}$ are part of a basis of this space whose other elements pair to zero with the $e_{i,c}$.
Every root and every weight of $\bfN_{\Bv}$ is a difference of two $\bar w$'s, and $\bar w_{i,1}$ is invariant under $W_{\varpi_i}$, so $E=r_{\varpi_i^-}(1)$ and $F=r_{\varpi_i}(\bar w_{i,1}^{D})$, with $D=1-\deg\omega_{e_i}$ and $\varpi_i,\varpi_i^-$ replaced by their images in $X_*(T/\Gm)$, are dressed monopole operators of $(\PGL_{\Bv},\bfN_{\Bv})$.
They are given by \cref{eq:EF-abelianized} with every $w$ replaced by the corresponding $\bar w$, and the proof of \cref{lem:unit-bracket} applies verbatim, with $\partial_{i,c}$ the derivation dual to $\bar w_{i,c}$ for this basis.
\end{proof}
\ifanindex
\IndexOfNotation
\fi

\defbibheading{nomark}{\section*{\refname}}
{\emergencystretch=1em\printbibliography[heading=nomark]}
\end{document}